\documentclass[11pt]{article}  
\usepackage{amsfonts}
\usepackage{animate}

\usepackage{geometry}

\usepackage{animate} 
\usepackage{amsfonts} 
\usepackage{graphicx}
\usepackage{color}
\usepackage{rotating}
\usepackage{amsmath}
\usepackage{amssymb}
\usepackage{amsthm}
\usepackage{float}
\usepackage{url}
\usepackage{subfigure}

\usepackage{natbib} 

\usepackage{enumerate}
\usepackage{enumitem}

\usepackage{dsfont}

\usepackage{algorithm}
\usepackage{algorithmic}

\usepackage{array,arydshln}

\newtheorem{theorem}{Theorem}[section]

\newtheorem{corollary}[theorem]{Corollary}
\newtheorem{proposition}[theorem]{Proposition} 
\newtheorem{remark}{Remark}[section]

\usepackage{soul} 

\usepackage{hyperref} 

\usepackage{xcolor}
\hypersetup{
	colorlinks,
	linkcolor= {blue!90!black}, 
	citecolor={blue!60!black},
	urlcolor={blue!80!black}
}

\newcommand\bb {\mathbf b}

\newcommand\bu {\mathbf u}
\newcommand\bv {\mathbf v}

\newcommand\bx {\mathbf x}
\newcommand\by {\mathbf y}
\newcommand\bz {\mathbf z}

\newcommand\bA {\mathbf A}

\newcommand\bH {\mathbf H}

\newcommand\bX {\mathbf X}

\newcommand\indica {\mathbb{I}}

\newcommand\wa {\widehat{{a}}}
 
\newcommand\wb {\widehat{{b}}}
\newcommand\wbb {\widehat{\bb}} 

\newcommand\wde {\widehat{{d}}}

\newcommand\wefe {\widehat{f}}

\newcommand\wm {\widehat{m}}

\newcommand\wqu {\widehat{q}}
\newcommand\werre {\widehat{r}}

\newcommand\wu {\widehat{u}}
\newcommand\wv {\widehat{v}}

\newcommand\ww {\widehat{w}}

\newcommand\wbu {\widehat{\bu}}

\newcommand\wbA {\widehat{\bA}}

\newcommand\wF {\widehat{F}}

\newcommand\wG {\widehat{G}}

\newcommand\wtm {\widetilde{m}}

\newcommand\wterre {\widetilde{r}}

\newcommand\wtF {\widetilde{F}}

\newcommand\itB {{\mathcal{B}}}

\newcommand\itC {{\mathcal{C}}}

\newcommand\itJ {{\mathcal{J}}}
\newcommand\itK {{\mathcal{K}}}

\newcommand\itS {{\mathcal{S}}}

\newcommand\balfa {\mbox{\boldmath $\alpha$}}

\newcommand\bthe {\mbox{\boldmath $\theta$}}
\newcommand\bthech {\mbox{\scriptsize\boldmath $\theta$}}

\newcommand\wgamma {\widehat{\gamma}}

\newcommand\wlam {\widehat{\lambda}}

\newcommand\wsigma {\widehat{\sigma}}

\newcommand\wtheta {\widehat{\theta}}
\newcommand\wbthe {\widehat{\bthe}}

\def\real{\mathbb{R}}

\newcommand{\esp}{\mathbb{E}}

\newcommand{\convdist}{ \buildrel{D}\over\longrightarrow}

\newcommand{\trasp}{^\top}
\newcommand{\tras}{\top}

\newcommand\bcero {{\bf{0}}}
\newcommand\buno {{\bf{1}}}

\def\dst{\displaystyle}

\def\argmin{\mathop{\mbox{argmin}}}

\def\IF{\mbox{IF}}

\def\EIF{\mbox{EIF}}

\newcommand{\identidad}{\mbox{\bf I}}

\def\dst{\displaystyle}

\def\square{\ifmmode\sqr\else{$\sqr$}\fi}
\def\sqr{\vcenter{
         \hrule height.1mm
         \hbox{\vrule width.1mm height2.2mm\kern2.18mm
\vrule width.1mm}
         \hrule height.1mm}}

\newcommand{\eme}{\mbox{\scriptsize \sc m}}

\newcommand\cl {\mbox{\footnotesize  \sc cl}}

\newcommand{\tuk}{\mbox{\scriptsize \sc t}}

\newcommand{\med}{\mbox{\footnotesize \sc med}}
\newcommand{\ini}{\mbox{\footnotesize \sc ini}}

\usepackage[utf8]{inputenc}

\usepackage{xr}

\usepackage{soul} 
	
\begin{document}
	
	\title{Empirical Influence Function for Nonparametric Regression: The Compositional Covariates Case
	} 
	\author{Ana M. Bianco$^1$, Graciela Boente$^2$\\
	$ $	\\
		$^{1}$Instituto de C\'alculo, Universidad de Buenos Aires and CONICET,   Argentina \\ 
 $^{2}$Departamento de Matem\'aticas and Instituto de C\'alculo, \\
 Universidad de Buenos Aires and CONICET,   Argentina
	}
	\date{}
	\maketitle

\begin{abstract}
 Empirical influence functions are a useful tool to  measure the influence of outlying observations on a given estimator. In this paper, we consider an homoscedastic nonparametric regression model and we obtain  an expression for the empirical influence functions of     robust $M-$smoothers and robust local linear $M-$smoothers. Unlike the parametric case where usually the Hampel's influence function is computed, the obtained empirical influence functions depend on those of the preliminary scale   and initial regression estimators used. For that reason, we also provide an expression for the influence function of the global $M-$scale estimator and we introduce  a local median estimator based on a smoothed empirical conditional distribution for which the empirical influence is computed. By means of a synthetic data, we illustrate the behaviour of the empirical influence functions of the classical and robust procedures.
		 		
\end{abstract}

	\normalsize

\section{Introduction}{\label{sec:EIF}}
The goal of robust statistics is to develop procedures that are less sensitive to outliers than classical methods. Understanding the effect of individual observations on an estimator is crucial, especially in the presence of data contamination.
One way to assess robustness to a single outlier is through the empirical influence function \citep{Tukey:1977}, which evaluates how an estimator behaves when  a new arbitrary observation is introduced in the sample.  

 The empirical influence function (EIF) has proven to be practical for diagnostic purposes and graphical analysis, as it provides a foundation for outlier detection methods.  \citet{Mallows:1974} considered an influence function for small samples related to the influence function defined by \citet{hampel:1974}  computed at the sample empirical distribution \citep[see][]{hampel:etal:2011}. Unlike the theoretical influence function, which is defined in terms of an underlying distribution, the EIF is computed directly from the sample, making it particularly useful in applied settings. In robust statistics, the EIF serves as a cornerstone for comparing estimators and designing methods that remain informative even when data deviate from ideal assumptions.

In parametric models this topic is widely developed, but it has received less attention in the nonparametric literature. A smoothed  functional approach to nonparametric kernel estimators was introduced by \citet{Sahalia:1995} and used by \citet{tamine:2002} to define a smoothed influence function in nonparametric regression.  \citet{Manchester:1996} developed a graphical method to visualize the sensitivity of a scatter plot smoother to outlying observations.
To evaluate the impact of vertical outliers on the proposed estimators, we will follow an approach similar to that given by \citet{Manchester:1996} and  \citet{boente:rodriguez:2010}. However, instead of considering the finite--sample version of the influence function introduced by \citet{Tukey:1977}, our focus will be on the \textsl{empirical influence function} defined by  \citet{Mallows:1974}. This function represents the influence of the estimator computed for the empirical distribution, thereby offering a robust measure of sensitivity to outliers. 
 
 However, the cited bibliography deals with Euclidean variables, that is, elements of the space $\real^d$ or, when considering nonparametric regression models as in \citet{tamine:2002}, \citet{Manchester:1996} and \citet{boente:rodriguez:2010}, with Euclidean covariates. Nevertheless, in many circumstances data sets are compositional in the sense that only the proportions between variables rather than their absolute values are informative. This  occurs, for instance, in 
chemical and geological sciences, where  examples of compositional data may be the composition of a rock  expressed in terms of the  proportion or percentage of different compounds,  the nutrient information on food labels or the proportions of pollutants in air. \citet{Pawlowsky:Buccianti:2011} and the references therein constitute a guide on compositional data. This type of data is usually represented by proportions or percentages.

 Loosely speaking, compositional  data  refers to a multivariate vector with  positive components that sum up a constant, typically the unity.   
More precisely,  a compositional datum is a  $D-$dimensional vector $\bx=(x_1,\dots,x_D)\trasp$ belonging to the simplicial sample space $ \{\bx=(x_1,\dots,x_D): x_i > 0, 1 \le i\le D $, $\sum_{i=1}^Dx_i= \kappa \} $, 
where $\kappa$ is a positive constant.  Since the information is given in terms of the ratio between the components, it is preserved by multiplying by any positive number, thus typically $\kappa$ is taken equal to 1. A key point is that in this kind of data the information that matters lies in the relation between the compositional elements. That is,  the interest of one component relies on its relative size with respect to others.

 The particular geometry of the simplex deserves the development of specific methodology to analyze compositional data where the focus is on the relative information, not on the absolute one.  Regression models, variable selection,  classification, clusters and  dimensionality reduction techniques need to be reformulated in this context.
 
Compositional data (CODA) have been studied from two points of view. The Raw Data Analysis (RDA)   uses multivariate methods to standardized raw data. Among the articles   following this   approach we can mention \cite{Baxter:etal:2005} and \citet{Baxter:Freestone:2006}.  However, the constraint to a constant sum  may be a serious restriction for the application of standard statistical techniques since spurious negative correlation is present among the components of the composition, as early noted by \citet{Pearson:1897}. In this sense, in compositional analysis as when dealing with data belonging to   manifolds such as the sphere,   the sample space must be equipped with a suitable structure and geometry. In his works, \citet{Aitchison:1982} and the first edition of \citet{Aitchison:2003}, published in 1986, laid the groundwork for a geometry of the simplex. This pioneering proposal established a proper definition for sum, scalar multiplication and inner product within the simplex, thus equipping it with the structure of a vector space, known as Aitchison geometry.
 In this way he overcame the problem of a constraint sum and from there, a  toolbox with different statistical methods was developed by tailoring to the context of compositional data very popular statistical techniques.  
In recent years, several reviews on compositional data have been published, highlighting the significant interest in this area. Notable contributions include the above mentioned \citet{Aitchison:2003} as well as \citet{Alenazi:2021}, \citet{Boogaart:etal:2020}, and \citet{Greenacre:2021}.

 Regression techniques play a central role in statistical analysis and we will focus on the case  where we deal with compositional covariates and real scale responses.  Historically, the first approach  in this context was  parametric  based on linear models. In a seminal paper, \citet{Aitchison:BaconShone:1984} overcame the constant-sum constraint by introducing   log-contrast models, build upon suitable transformations of compositional data.
  It is important to note that, in this framework, the direct interpretation of linear models is less straightforward than with regular covariates.   
  Hence,  in this paper, following and alternative approach, we deal with a nonparametric regression model  with simplicial covariates  which offers  greater flexibility. This model was first considered in \citet{Marzio:etal:2015} who  introduced nonparametric estimators of the regression function by means of simplicial kernels. However, since these kernel estimators are based on weighted means they are sensitive to the presence of outliers among the responses, as it will be illustrated by the empirical influence function. To overcome this problem, \citet{bianco:etal:2026} considered robust  proposals based on local constant $M-$smoothers and local linear $M-$smoothers based on a preliminary robust scale estimator and a bounded score function.
 
 In this paper, we will   study the empirical influence function of the robust  local constant and local linear kernel estimators defined in \citet{bianco:etal:2026} under an homoscedatic nonparametric regression model with simplicial covariates. We  assume that the coordinates of the compositional data are strictly positive to appropriately utilize the Aitchison geometry, which will be defined below. This means that the covariates lie within the set $\itS^D=\left\{\bx=(x_1,\dots,x_D)\trasp: x_i > 0, \, 1 \le i\le D, \, \sum_{i=1}^Dx_i= 1 \right\}$.  Throughout the paper, when computing  the empirical influence functions of the local  $M-$smoothers, we will consider a dataset $\{(y_i,\bx_i)\}_{1\le i\le n}$   such that $y_i\in \real$, $\bx_i\in \itS^D$ and $(y_i, \bx_i) $    satisfies  
\begin{equation}
	\label{eq:modelosimpl-real}
	y_i=m(\bx_i)+\sigma \,\epsilon_i\;,  
\end{equation}
with the error $\epsilon_i$  independent of the simplicial vector $\bx_i$ and $\sigma$ is the unknown scale parameter.  Moreover, to identify the regression function $m$, we further assume that $\epsilon_i$ has a symmetric distribution around $0$, in this way we avoid the classical assumptions on the existence of a first and second moments.

 The paper is organized as follows.  Section \ref{sec:tour},  provides an overview of Aitchison geometry and nonparametric regression estimators with compositional data. More precisely,  Section \ref{sec:aitgeo} recalls the basic concepts of the logratio geometry, which facilitates the definition in Section   \ref{sec:def-est} of local constant and local linear $M-$smoothers. We then present  in Section \ref{sec:EIF-notions} the background on the influence curve. Section \ref{sec:IFlocalconstant} is devoted to obtain the empirical influence functions of   the robust $M-$smoother and robust local linear $M-$smoother, respectively. As the influence functions under study are driven by the behavior of  auxiliary estimators, their influence functions are obtained in Section \ref{sec:IF-auxiliares}.  More precisely, empirical influence functions of the preliminary robust scale estimator, which also depends on an initial robust regression estimator is derived in Section \ref{sec:IF-scale}. Finally, in Section \ref{sec:IF-SMOOTH-median}, we introduce  a local median estimator based on a smoothed empirical conditional distribution which provides an initial robust but inefficient regression estimator. More generally, we also consider an estimator of the conditional quantile function based on this smoothed conditional distribution estimator. To assess its sensitivity to vertical outliers, we derive its  empirical influence function,  which allows to  obtain the empirical function of the local median estimator as a particular case. The behavior of the empirical influence function of the robust $M-$smoother and robust local linear $M-$smoother is illustrated in Section \ref{sec:numericalstudy}, on a synthetic data set. The obtained results reveal the sensitivity to vertical outliers of the classical local mean estimator and local linear  smoothers and the stability of their robust counterparts, when a robust scale estimator is used.

\section{A guided tour of nonparametric regression with CODA covariates and  influence measures}{\label{sec:tour}}
\subsection{Aitchinson geometry}{\label{sec:aitgeo}}
 A suitable geometry for the simplex requires definitions of addition, subtraction, and an inner product that are compatible with its structure. This is precisely the main contribution  in \citet{Aitchison:1982,Aitchison:2003} who introduced   a geometry specifically suited to compositional data, also known as the logratio geometry. To this aim, first,  \citet{Aitchison:1982} defined a projection of any point with positive coordinates in $\real^D$
onto the simplex by dividing each coordinate by the sum of all of them. 
In this way, the simplex can be viewed as representing an equivalence class. This mapping is known as the closure operator and is defined as
$$\itC(\bu)=\itC(u_1 ,\dots, u_D )=\left(\frac{  u_1}{\sum_{j=1}^D u_j}, \dots, \frac{  u_D}{\sum_{j=1}^D u_j}\right)\trasp\,.$$ 

 The operations on the simplex that are analogous to vector addition and scalar multiplication in an Euclidean space, referred to as perturbation and powering, respectively, are defined using logarithmic properties. More precisely, given $\bx, \by \in \itS^D$ and $\alpha\in \real$, we have that  $\bx \oplus \by= \itC(x_1\,y_1,\dots, x_D\,y_D)$ and $ \alpha\odot \bx= \itC(x_1^{\alpha},\dots,x_D^{\alpha} ) $. Under these operations, the simplex acquires the structure of a vector space.  Then, \citet{Aitchison:1982}  introduced an inner product,   also based on logarithmic ratios, as
$$\langle \bx, \by\rangle_a = \frac{1}{D}\sum_{i<j}   \log\left(\frac{x_i}{x_j}\right)\,\log\left(\frac{y_i}{y_j}\right) = \sum_{j=1}^D \log\left(\frac{x_j}{g_D(\bx)}\right)\,\log\left(\frac{y_j}{g_D(\by)}\right)\,,$$
for any $\bx, \by \in \itS^D$, where $g_D(\bx)= \left(\prod_{\ell=1}^D x_\ell\right)^{1/D}$ is the geometric mean of the components of $\bx$. From this inner product  the corresponding notions of distance, $d_a$, and norm, $\|\cdot\|_a$, can be defined. 

 Equipped with these operations, the simplex becomes an Euclidean space of dimension $D-1$. In particular, it admits an orthonormal basis that allows the construction of an isometric isomorphism, known as the isometric log-ratio ($ilr$) transformation which has some advantages with respect to   previously proposed transformations, see \citet{Egozcue:etal:2003} for a discussion. This transformation maps a point in the simplex in $\real^D$ to a point in $\real^{D-1}$, while preserving norms and, consequently, distances between points. This property is fundamental when addressing regression problems involving compositional data. We refer to \citet{Egozcue:etal:2003} for   details regarding the construction of this transformation.  Since the $ilr$ transformation defines an isomorphism between $\itS^D$ and $\real^{D-1}$,
 for $\bx, \by \in \itS^D$, $\alpha\in \real$, we have that $ilr(\bx\oplus \by)= ilr(\bx)+ilr(\by)$ and $ilr( \alpha\odot \bx)=\alpha\, ilr(\bx)$. Furthermore, it exhibits the property of being isometric meaning that for any $\bx, \by\in\itS^D$, we have that $ d_a (\bx, \by) =\| ilr(\bx) - ilr(\by) \|$, where from now on $\|\cdot\|$ and $\langle \cdot, \cdot\rangle$ will stand for the usual Euclidean norm and inner product in $\real^{D-1}$. This property entails  that Aitchison norms and distances are translated into ordinary ones in the ilr-space. Besides, we also have that $\langle \bx, \by\rangle_a = \langle ilr(\bx), ilr(\by)\rangle   $. 

 It is worth mentioning that even when the $ilr-$coordinates depend on the basis choice, the fact that the transformation provides and defines an isometric  isomorphism   between the simplex equipped with the inner product $\langle \cdot, \cdot\rangle_a$ and the Euclidean space  $\real^{D-1}$ with the usual inner product, ensures  that the  simplicial kernel to be defined in \eqref{eq:nucleoitK} below  is invariant when changing the orthonormal basis for $\itS^D$. This fact, which is a key point for kernel based estimators, was already  mentioned in    \citet{Marzio:etal:2015} and \citet{bianco:etal:2026} and guarantees that the nonparametric estimators to be defined in Section \ref{sec:def-est}  will not depend on the basis choice. 

 The isometric log-ratio  transformation allows to construct a measure on the simplex, namely, the Aitchison measure  $\lambda_a$, which is built from the Lebesgue measure on the $ilr-$coordinates space.  More precisely, let   $\lambda$ stands for the Lebesgue measure and consider an orthonormal basis on $\itS^D$, its  corresponding $ilr-$transformation into coordinates and  an open interval $\itB$  on $\real^{D-1}$, that is, $ \itB=\left\{ (x_1,\dots,x_{D-1})\trasp  \in \real^{D-1} \mbox{ such that }  a_i < x_i < b_i,  1 \le i\le D-1\right\}\,.$ 
Denote $\itB^*=ilr.inv(\itB)\subset \itS^D$, where $inv.ilr:\real^{D-1}\to \itS^D$ is the inverse of the $ilr$ transformation corresponding to the considered basis, the Aitchison measure of $\itB^*$ is given by $\lambda_a(\itB^*)=\lambda(\itB)$.

\subsection{Nonparametric estimators with compositional covariates}{\label{sec:def-est}}
To define the robust estimators of the regression function $m(\bx)$, let $\itK: \real\to \real$ be a continuous even function with maximum at 0 such that $\int \itK(x) dx< \infty$.
The $D-$simplicial kernel can be defined for any   $\bu \in \itS^D$ as
 \begin{equation}
 \label{eq:nucleoitK}
  K(\bu) =\frac{\itK\left(\left\|\bu\right\|_a \right)} {\int_{ \itS^{D}} \itK\left(\left\|\bv\right\|_a\right) d \lambda_a(\bv)}  \,.
  \end{equation} 
 Noting that  $\left\|\bu\right\|_a= \left\|\bu^*\right\|$, where $\bu^*= ilr(\bu)$,  we have
$K(\bu)=\widetilde{K}\left(\bu^*\right) $ where \linebreak $ \widetilde{K}\left(\bu^*\right)={\itK\left(\left\|\bu^*\right\|\right)}\{\int_{\real^{D-1}} \itK\left(\left\|\bv^*\right\|\right) d\bv^*\}^{-1}$. 
The kernel $K$ is a density on $\itS^D$ with respect to
the Aitchison measure, whereas $\widetilde{K}$ is a density on $\real^{D-1}$ with respect to the Lebesgue measure.

As with Euclidean kernel smoothers, bandwidth parameters are needed. Thus, let $\bH\in \real^{(D-1)\times (D-1)}$   be  a symmetric positive definite matrix that will play the role of the smoothing parameter. A simplicial kernel centred at
$\bx\in \itS^D$   and rescaled by $\bH$, is defined, for any    $\bu \in \itS^D$, as 
\begin{equation}
	\label{eq:nucleoK}
	K_{\bH} (\bu\ominus \bx)= \frac{1}{\mbox{det}(\bH)}\widetilde{K}\left\{\bH^{-1} (\bu^*-\bx^* )\right\}=\widetilde{K}_{\bH} \left(  \bu^*-\bx^* \right)\,,
\end{equation}
 where $\ominus$ stands for the difference perturbation in  Aitchison geometry,  $\bu^*=ilr(\bu)$ and $\bx^*=ilr(\bx)$. 
 
 Then,  given $\bx\in \itS^D$,  the simplicial kernel weights  $w_i(\bx)$ are defined as 
\begin{equation}
	\label{eq:nucleo}
	w_i(\bx)= K_{\bH} (\bx_i\ominus \bx)\; \left\{\sum_{j=1}^n    K_{\bH} (\bx_j\ominus \bx)\right\}^{-1}\;.
\end{equation}
For completeness, denote $	\wF(y|\bX=\bx)$ the empirical conditional distribution function, i.e.,
$	\wF(y|\bX=\bx) = \sum_{i=1}^n w_{i}(\bx) \indica_{(-\infty,y]}(y_i)  $,
with $w_i(\bx)$ the kernel weights defined in \eqref{eq:nucleo}.

The robust  estimators proposed in \citet{bianco:etal:2026} are defined using two steps: first an initial robust   scale estimator is computed from a preliminary local regression estimator, and  secondly,  
a local $M-$smoother or a local linear $M-$smoother is calculated using 
a bounded loss function and standardized residuals,  as it is usual for $M-$estimators.  
In what follows the loss function  $\rho$ will be a $\rho$-function as defined in \cite{Maronna:etal:2019} in the sense that it satisfies condition \ref{ass:rho} below.  
\begin{enumerate}[label=\textbf{R\arabic*}]
\item\label{ass:rho}: The function $\rho : \real \to [0, \infty)$ is 
continuous, even, non-decreasing on $[0,+\infty)$, and such that $\rho(0)=0$. Moreover, $\lim_{u\to \infty} \rho(u)\ne 0$ and if $0 \leq u< v$ with $\rho(v) < \sup_u \rho(u)$ then $\rho(u)<\rho(v)$. When $\rho$ is bounded, we assume that $ \sup_u \rho(u)=1$.
	\end{enumerate}

 In some of our derivations  as well as in  the results provided in Sections \ref{sec:IFlocalconstant} and \ref{sec:IF-scale} we will also require assumptions \ref{ass:psi} and \ref{ass:psiprime}  given by:   

\begin{enumerate}[label=\textbf{R\arabic*}]
 \setcounter{enumi}{1}

\item\label{ass:psi}: $\rho(t)$ is continuously differentiable with first derivative $\psi =\rho^{\prime} $.
\item\label{ass:psiprime}: $\psi(t)$ is continuously differentiable with derivative  $\psi^{\prime} =\rho^{\prime\, \prime}$.
\end{enumerate}

A widely used family of bounded $\rho$-functions satisfying \ref{ass:rho} to \ref{ass:psiprime} is given by Tukey's biweight function 
$\rho_{\,\tuk}(t) =\min\left(1 - (1-t^2)^3, 1\right)$.

Since   model \eqref{eq:modelosimpl-real} is homoscedastic, a preliminary global robust scale estimator $\wsigma$ is needed to measure the size of the residuals.   To compute the preliminary scale estimator, the practitioner needs to have at hand a robust initial estimator of the regression function, that will be denoted $\wtm_{\ini}(\bx)$. As mentioned above, a common choice is the median of the empirical conditional distribution $\wF(y|\bX=\bx) $. However,  since the empirical distribution function is not continuous,  in Section \ref{sec:IF-SMOOTH-median}, we will present an estimator based on a smoothed version of   $\wF(y|\bX=\bx) $ that will be helpful to derive the empirical influence function. From now on, we denote $\rho_c(r) = \rho(r/c)$   with $\rho$ a function satisfying \ref{ass:rho} and $c$ a positive constant. Note that if $\rho$ satisfies  \ref{ass:rho}, then $\rho_c(t)=\rho(t/c)$ also satisfies \ref{ass:rho} for any $c>0$.  
  
Regarding the first step, we consider as scale estimator, the $M-$scale   $\wsigma$   defined as the solution in $s$ of
\begin{equation}\label{eq:Sescala}
	\frac 1n \sum_{i=1}^n   \rho_{c_0} \left(  \frac{ \wterre_{i}}{s} \right) \, = b \,,
\end{equation} 
 where $\wterre_{i}=y_i-\wtm_{\ini}(\bx_i)$ and $c_0 > 0$ is a user--chosen tuning constant. 
When $\rho$ is the Tukey's biweight function, the choice  
$c_0 = 1.54764$ and $b=1/2$ ensures that the estimator is Fisher--consistent for normal errors.

 With respect to the second step,  local $M-$smoothers may be defined using a $\rho-$function $\rho_{c_1}$ where $c_1>c_0$ as the minimizer $ \wm(\bx) $ of $\wgamma (\bx,a,\wsigma)$, where 
	\begin{equation*}
		\wgamma(\bx,a,\varsigma)= \sum_{i=1}^{n}  w_i(\bx) \, \rho_{c_1}\left( \frac{ y_{i}-a}{\varsigma}\right)\,,
		\label{eq:funcionwgama}
	\end{equation*}
	that is,
\begin{equation}
		\wm(\bx)= \argmin_{a\in \real}\sum_{i=1}^{n}  w_i(\bx) \, \rho_{c_1}\left( \frac{ y_{i}-a}{\wsigma}\right)\,.
		\label{eq:Msmooth}
	\end{equation}
		It is worth mentioning that when $\rho_{c_1}$ satisfies \ref{ass:psi} and  $\psi_{c}(t)=\rho^{\prime}_{c}(t) $,  $\wm(\bx) $ is  the solution   of 
	$ \wlam(\bx,\wm(\bx),\wsigma)=0$,  with
	\begin{equation*}
		\wlam(\bx,a,\varsigma)= \sum_{i=1}^{n}  w_i(\bx) \, \psi_{c_1}\left( \frac{ y_{i}-a}{\varsigma}\right)\,,
		\label{eq:funcionwlamda}
	\end{equation*}
	meaning that
	\begin{equation}
		\frac{1}{n} \sum_{i=1}^{n} K_{\bH} \left(  \bx_i \ominus \bx\right)\, \psi_{c_1}\left( \frac{ y_{i}-\wm(\bx)}{\wsigma}\right)=0\,.
		\label{eq:ceroMsmooth}
	\end{equation}
	Furthermore, if $\psi$ is an increasing function,  as when choosing the Huber function,   \eqref{eq:ceroMsmooth} has a unique solution. 
	
Besides, the robust local linear $M-$smoother is defined as  $\wm(\bx)=\wb_0$, where
\begin{equation}
\label{eq:est-rob-llin}
(\wb_0, \wbb_1)=\argmin_{(b_0, \bb_1): \bb_1\trasp \buno_D=0}\sum_{i=1}^n   w_i(\bx)\, \rho_{c_1}\left\{\frac{y_i-b_0-\bb_1\trasp \log(\bx_i\ominus \bx)}{\wsigma }\right\}   \,. 
\end{equation}
 As mentioned in \citet{Marzio:etal:2015}, the restriction $\bb_1\trasp \buno_D=0$ is related to the notion of $C-$differentiability \citep[see][]{Barcelo:etal:2011} of the regression function $m$ at $\bx$. As above, the function $\rho_{c_1}$ is a $\rho-$function and $\wsigma $ is a preliminary estimator of $\sigma$. As mentioned in \citet{bianco:etal:2026}
using the $ilr$ transformation, we have that  $\wm(\bx)=\wb_0$, where
\begin{align*}
(\wb_0, \wbb_1^{*})&=\argmin_{(b_0, \bb_1^{*})}\sum_{i=1}^n  w_i(\bx)\, \rho_{c_1}\left\{\frac{y_i-b_0-\bb_1^{*\tras}  \left(ilr(\bx_i) - ilr(\bx)\right)}{\wsigma }\right\}  \\
& = \argmin_{(b_0, \bb_1^{*})}\frac{1}{n}\sum_{i=1}^n  K_{\bH} \left(  \bx_i \ominus \bx\right)\, \rho_{c_1}\left\{\frac{y_i-b_0-\bb_1^{*\tras}  \left(ilr(\bx_i) - ilr(\bx)\right)}{\wsigma }\right\} \,,
\end{align*}
 with 	$\bb_1^{*}\in \real^{D-1}$.  Moreover, $(\wb_0, \wbb_1^{*})$ satisfies
	\begin{equation}
	\frac{1}{n}\sum_{i=1}^n K_{\bH} \left(  \bx_i \ominus \bx\right)\, \psi_{c_1}\left\{\frac{y_i-\wb_0-\wbb_1^{*\tras}  \left(ilr(\bx_i) - ilr(\bx)\right)}{\wsigma }\right\}  \left(\begin{array}{c}
		1\\
		ilr(\bx_i) - ilr(\bx)
	\end{array}\right)=\bcero\,.
	\label{eq:estimadoreslineal}
	\end{equation}
It is worth mentioning that the simplicial kernel estimators defined in \citet{Marzio:etal:2015} correspond to the choice $\rho(t)=t^2/2$ and they do not use a preliminary scale estimator. As shown in Sections \ref{sec:IFlocalconstant} and \ref{sec:IF-scale} below, it will become evident that in order to obtain resistant estimators, the loss function  $\rho_{c_0}$ and the score function $\psi_{c_1}$ should be  bounded functions. 

\subsection{Different notions of influence}{\label{sec:EIF-notions}}
 The idea of contaminating a distribution with a small amount of arbitrary  data has a long history in statistics and, in particular, in robustness. In the framework of parametric models,  to measure the sensitivity of an estimator of a parameter in $\real^d$ \citet{hampel:1974} introduced the notion of influence function, mathematically related to the G\^ateaux derivative. 
 
 Let $\bz_1,\dots, \bz_n$ be i.i.d. random variables such that $\bz_i\in \real^k$
 and  $\bz_i\sim P_{\bthech}$, with $\bthe\in \Theta\subset \real^d$.
 Assume that we consider a Fisher--consistent functional $T$, that is, $T(P_{\bthech})=\bthe$, which by the \textit{plug--in principle} is naturally estimated through $\wbthe_n=\wbthe(\bz_1,\dots, \bz_n)=T(P_n)$, where  $P_n$ is the empirical probability measure.  To approximate the behaviour of $\wbthe_n$ in presence of a small fraction $\delta$ of identical outliers, consider the point mass contamination distribution $P_{\delta,\bz}=(1-\delta)\;P+\delta\;\Delta_{\bz}$, where $\Delta_{\bz}$ is the point mass at $\bz$. Then,  the influence function of $T$ at $P$ is defined as 
$${\IF(\bz,T,P)=\lim_{\delta\to 0}\frac{T(P_{\delta,\bz})-T(P)}{\delta}}\,.$$ 
Under mild conditions, the influence curve has some well known properties, namely, $\int \IF(\bz,T,P)dP=0$,  besides, if $\IF(\bz,T,P_\delta)$ exists for   $P_\delta=(1-\delta)\;P+\delta\;Q$, where $Q$ denotes any arbitrary probability measure, then we have an expansion of the form 
$$T(Q)-T(P)=\int_0^1\left[\int \IF(\bz,T,P_t) d(Q-P)(\bz)\right]dt \,.$$ 
Moreover,  the influence function is useful to approximate the asymptotic variance since, under mild assumptions, we get that  $\sqrt{n}\left(\wtheta_n-T(P)\right)\convdist N(0, V(T,P))$, where
 $V(T,P)=\esp \left(\IF(\bz,T,P) \IF(\bz,T,P)\trasp\right)$.
 The influence function  also gives rise to another measure of robustness known as the gross--error--sensitivity defined as
 $\gamma^{\star}(T, P)= \sup_{\bz}\|\IF(\bz,T,P)\|$.

The extension of these concepts to nonparametric regression statistics is not straightforward, since local averages are not functionals of the empirical distribution.
\citet{Sahalia:1995} introduced a smoothed functional approach that allows to study the influence of each observation to nonparametric kernel estimators through a smoothed version of the influence function; it applies  to nonparametric regression and nonparametric density estimators as well. Furthermore, assuming Hadamard differentiability of the related functional, \citet{Sahalia:1995}'s Generalized Delta Theorem provides an expression for the asymptotic variance which mimics the result given in the parametric setting mentioned above. Later on, 
 \citet{tamine:2002} introduced a smoothed influence function for nonparametric regression, providing a theoretical tool to assess the robustness of kernel--based estimators to outliers. However,  these approaches   do not cover the case of local linear estimators since they are restricted to local averages.
 
The empirical influence function represents an alternative path, since it focusses on the finite-sample influence function rather than its population counterpart.   For parametric models, on the one hand,  \citet{Mallows:1974} introduced the \textit{empirical influence} as  
 $$\widehat{\IF}(\bz)=\dst\lim_{\delta \to 0}\dst \frac{\wbthe_{\delta,n}-\wbthe_{n}}{\delta}\,,$$ 
 where $\wbthe_{\delta,n}$ is the estimator computed giving mass  $({1-\delta})/{n}$ to each $ \bz_i$, $ 1\leq i\leq n$,  and  mass $\delta$ to   $ \bz$.  When  $\wbthe_{n}= T(P_n)$, $\widehat{\IF}(\bz)$ corresponds to $\IF(\bz,T,P_n)$.
On the other hand, 
\cite{Tukey:1977} defined  the \textit{sensitivity curve} as
$$SC_n(\bz)=n\left[\wbthe_{n}\left(\bz_1,\dots,\bz_{n-1},\bz\right)-\wbthe_{n-1}\left(\bz_1,\dots,\bz_{n-1}\right)\right]\; , $$
where $SC_n(\bz)$ corresponds to take $\delta=1/n$ and  $P=P_{n-1}$ in the definition of influence function, when $\wbthe_{n}= T(P_n)$. Essentially, this measure compares the estimator based on $n-1$ observations with the resulting one after an arbitrary datum $\bz$ is added.
\cite{hampel:etal:2011} presented  another version of the \textit{empirical influence}, defined by a plot of $\wbthe_{n}(\bz_1,\dots,\bz_{n-1},\bz)$ as a function of $\bz$. Note that the \textit{empirical influence} defined in \citet{hampel:etal:2011} is just a translated and rescaled version of the   \textit{sensitivity curve} and may be related to the jackknife  variance \citep[see][page 95]{hampel:etal:2011}.

In the nonparametric setting, \cite{Manchester:1996} introduced a graphical method to display sensitivity of a scatter plot smoother, which is related to $SC_n(\bz)$.
To measure the impact of outlying observations on the  local $M-$estimators or on the local linear $M-$smoothers defined in \cite{bianco:etal:2026}, we will follow a similar approach to that given by \cite{Manchester:1996} by adapting the empirical influence function defined by \cite{Mallows:1974}.

To define the empirical influence function of an estimator $\wm(\bx)$ of the regression function, let $(y_0,\bx_0)$ represent  a contaminating point  and denote $P_n$ the  empirical measure that gives weight  $1/n$ to each sample point, thus, $\wm(\bx)=\wm(P_n,\bx)$.  On the other hand, let $P_{n,\delta}$ be the empirical measure that gives mass  $({1-\delta})/{n}$
to each $(y_i,\bx_i)$, $ 1\leq i\leq n$,  and  $\delta$ to the  arbitrary  observation $(y_0,\bx_0)$. Denote $\wm_\delta(\bx)$ the regression estimator computed with this new sample. 
The empirical influence function  ($\EIF$) of $\wm(\bx)$   at $(y_0,\bx_0)$  is defined  as
\begin{eqnarray*}
 \EIF(\wm(\bx); (y_0,\bx_0))=\lim_{\delta\to 0} \frac{\wm_{\delta}(\bx)-\wm(\bx)}{\delta} \;.
\end{eqnarray*}
 A surface plot can be constructed varying the values of $(y_0,\bx_0)$ to see how  vertical  outliers affect the estimators of  the  regression function  $m(\bx)$ at $\bx$.

 \section{Empirical influence function of local   $M-$smoothers  and   local linear $M-$smoothers}{\label{sec:IFlocalconstant}}
We start by deriving the influence function of the local $M-$smoother  $ \wm(\bx) $   defined through \eqref{eq:Msmooth} at $(y_0,\bx_0)$,  where $y_0$ takes an arbitrary value. To avoid burden notation, from now on, we will just write $\EIF(\wm; (y_0,\bx_0))$ instead of $\EIF(\wm(\bx); (y_0,\bx_0))$,  when there is no confusion. 

The following  result  gives an expression for its empirical influence function. Note  that it depends on the $\EIF$ of the scale estimator. In this way, $\EIF(\wm;(y_0,\bx_0))$ will be bounded if the score function $\psi_{c_1}$ is bounded and if the scale estimator has a bounded empirical influence function.

\begin{proposition}{\label{prop:IF-localconstant}}
Assume that $\rho_{c_1}$    satisfies \ref{ass:rho} to \ref{ass:psiprime}, that $\EIF(\wsigma; (y_0,\bx_0))$  exists  and denote $\nu_{c_1}(t)=t\, \psi_{c_1}^{\prime}(t)$, with   $\psi_{c_1}$   the first derivative of $\rho_{c_1}$. For $\bx\in \itS^D$, define
\begin{align*}
\wu =\wu(\bx) &=  \frac{1}{n} \sum_{i=1}^n  K_{\bH} \left(  \bx_i \ominus \bx\right) \nu_{c_1}\left( \frac{y_i-\wm (\bx)}{\wsigma}\right)\,,
\\
\wde =\wde(\bx) & =\dst\frac{1}{n} \sum_{i=1}^n  K_{\bH} \left(  \bx_i \ominus \bx\right)\, \psi^{\prime}_{c_1}\left( \frac{y_i-\wm (\bx)}{\wsigma}\right)\,.
\end{align*}
Then, if $\wde\ne 0$, we have that
\begin{align}
\EIF(\wm;(y_0,\bx_0)) & = \frac{\dst \wsigma\, K_{\bH} \left(  \bx_0 \ominus \bx\right)\psi_{c_1}\left(\frac{y_0-\wm (\bx)}{\wsigma}\right)  
		 \,-\EIF(\wsigma; (y_0,\bx_0)) \,  \wu }
		 { \wde}\,.
		 \label{eq:IF-localconstant}
\end{align}
\end{proposition}

 \begin{remark}{\label{remark:wde}}
 The condition $\wde\ne 0$  is the sample counterpart of the usual assumption $\esp \psi^{\prime}_{c_1}\left( \epsilon_i\right)\ne 0$, which is a standard requirement to obtain robust regression estimators with the same rate of convergence as their classical counterparts. 
 \end{remark}
 
 To derive the empirical influence function of the local linear $M-$smoother defined through \eqref{eq:est-rob-llin}, we begin by noticing that we need to obtain an expression for the empirical influence function of the  vector of  coefficients $(\wb_0, \wbb_1^{*})$ solving \eqref{eq:estimadoreslineal}. 

\begin{proposition}{\label{prop:IF-locallinear}}
 Denote $\werre_i=y_i-\wb_{0}-\wbb_{1}^{*\tras}  \left(ilr(\bx_i) - ilr(\bx)\right)$ and  $\werre_0= y_0-\wb_{0 }-\wbb_{1 }^{*\tras}   \left(ilr(\bx_0) - ilr(\bx)\right)$. Assume that  $\rho_{c_1}$    satisfies \ref{ass:rho} to \ref{ass:psiprime}    and denote  $\psi_{c_1}$  the first derivative of $\rho_{c_1}$. Moreover, assume that   $\EIF(\wsigma; (y_0,\bx_0))$  exists and that, for $\bx\in \itS^D$, the matrix $\wbA=\wbA(\bx)$ defined as 
$$\wbA= \frac{1}{n } \sum_{i=1}^n K_{\bH} \left(  \bx_i \ominus \bx\right)\, \psi_{c_1}^{\prime}\left(\frac{\werre_i}{\wsigma}\right)  \left(\begin{array}{c}
		1\\
		ilr(\bx_i) - ilr(\bx)
	\end{array}\right) \left(\begin{array}{c}
		1\\
		ilr(\bx_i) - ilr(\bx)
	\end{array}\right)\trasp$$
	is non--singular.  Let $\nu_{c_1}(t)=t\, \psi_{c_1}^{\prime}(t)$. 
	Then,
\begin{equation}
\left(\begin{array}{c}
		 \EIF(\wm; (y_0,\bx_0)) \\
		\EIF(\wbb_1^*; (y_0,\bx_0)) 
	\end{array}\right)   = \wsigma \wbA^{-1}\left\{K_{\bH} \left(  \bx_0 \ominus \bx\right)\, \psi_{c_1}\left(\frac{\werre_0}{\wsigma }\right) \left(\begin{array}{c}
		1\\
		ilr(\bx_0) - ilr(\bx)
	\end{array}\right)  - \EIF(\wsigma; (y_0,\bx_0))  \wbu\right\}\,,
	\label{eq:IF-locallinear}
\end{equation}	
where  $\wbu=\wbu(\bx)$ is defined as
\begin{align*}
\wbu & = 
\frac{1}{n \;\wsigma}\sum_{i=1}^n K_{\bH} \left(  \bx_i \ominus \bx\right)\,\nu_{c_1}\left(\frac{\werre_i}{\wsigma}\right)  \left(\begin{array}{c}
		1\\
		ilr(\bx_i) - ilr(\bx)
	\end{array}\right)\,.
	\end{align*}
\end{proposition}

\begin{remark}{\label{remark:remark32}}
It is worth mentioning that,  since   the errors have a symmetric distribution  and are independent of the covariates and due to the fact that $\rho_{c_1}$ is even, we have that $\esp \left\{\psi_{c_1}^{\prime}\left(\epsilon_1\right) \epsilon_1\right\}=0$, which entails that 
$$\esp K_{\bH} \left(  \bx_1 \ominus \bx\right)\, \psi_{c_1}^{\prime}\left(\epsilon_1\right) \epsilon_1\left(\begin{array}{c}
		1\\
		ilr(\bx_1) - ilr(\bx)
	\end{array}\right)=\bcero\,.$$
However, $\wbu$ is a sample version of the previous expectation, where the true function $m(\bx_i)$ is replaced  in $\epsilon_i=(y_i- m(\bx_i))/\sigma$  by its linear approximation $\wb_{0}+\wbb_{1}^{*\tras}  (ilr(\bx_i) - ilr(\bx))$ around $ilr(\bx)$, making the expression of the empirical influence function depend on the $ \EIF$ of the scale parameter and showing the importance of selecting a resistant scale estimator beyond a bounded score function $\psi_{c_1}$ to ensure robustness of local linear $M-$smoothers.
\end{remark}

\begin{remark}{\label{remark:remark33}}
 An important implication of the results in Proposition  \ref{prop:IF-localconstant} is that they  also lead to expressions regarding the empirical influence function of  kernel local $M-$smoothers as studied in \citet{boente:fraiman:1989} or \citet{hardle:tsybakov:1988}. Indeed, by taking $\bx_i$ and $\bx$ instead of $ilr(\bx_i)$ and $ilr(\bx)$, Proposition \ref{prop:IF-locallinear} presents the empirical influence function of the kernel  local  linear $M-$smoothers considered in \citet{jiang:mack:2001}, a result which is unknown up to our knowledge. 
\end{remark}

\begin{remark}{\label{remark:remark34}}
Note that the classical estimators   correspond to the choice $\rho_{c_1}(t)=t^2/2$ and do not need a preliminary scale estimator to size residuals,  i.e., the scale estimator based on the contaminated sample   $\wsigma_\delta=1$ for any $\delta\ge 0$. Thus, using that in this case $\EIF(\wsigma; (y_0,\bx_0))\equiv 0$ and taking $\psi(t)=t$ and ${c_1}=1$, from \eqref{eq:IF-localconstant} and \eqref{eq:IF-locallinear}, it is easy to obtain the empirical influence function of the local mean and of the local linear estimators.
For the former, we have
\begin{align*}
\EIF(\wm_{\cl};(y_0,\bx_0)) & = \frac{\dst\, K_{\bH} \left(  \bx_0 \ominus \bx\right) \left(  y_0-\wm (\bx)  \right)}
		 {\dst\frac{1}{n} \sum_{i=1}^n  K_{\bH} \left(  \bx_i \ominus \bx\right)}\;,
		 \label{eq:IF-localconstant_CL}
\end{align*}
while for  the local linear estimator, the empirical influence function solves
\begin{equation}
\left(\hskip-0.051in
\begin{array}{c}
		 \EIF(\wm_{\cl}; (y_0,\bx_0)) \\
		\EIF(\wbb_{1,\cl}^*; (y_0,\bx_0)) 
	\end{array}
	\hskip-0.051in \right)   =   \wbA_{\cl}^{-1} K_{\bH} \left(  \bx_0 \ominus \bx\right)\, \left( y_0-\wb_{0, \cl }-\wbb_{1, \cl }^{*\tras}  (ilr(\bx_0) - ilr(\bx))\right)   \left(
	\hskip-0.051in
	\begin{array}{c}
		1\\
		ilr(\bx_0) - ilr(\bx)
	\end{array}
	\hskip-0.051in
	\right)   \,,
	\label{eq:EIFb0b1_CL}
\end{equation}	
where
\begin{equation}
\wbA_{\cl}=\wbA_{\cl}(\bx)=\frac{1}{n} \sum_{j=1}^n K_{\bH} \left(  \bx_j \ominus \bx\right)\,   \left(\begin{array}{c}
		1\\
		ilr(\bx_j) - ilr(\bx)
	\end{array}\right) \left(\begin{array}{c}
		1\\
		ilr(\bx_j) - ilr(\bx)
	\end{array}\right)\trasp\,,
	\label{eq:wA_CL}
\end{equation}
showing that in both cases the empirical influence function of the classical local   estimators of  the regression function  $m$ is not bounded as $|y_0|$ goes to infinity.
\end{remark}
 
 \begin{remark}{\label{remark:remarknueva}}
From \eqref{eq:EIFb0b1_CL}, we conclude that the empirical influence function of  the local linear estimator $\wm_{\cl}(\bx)$ at each sample point $(y_i,\bx_i)$ solves
\begin{equation*}
\left(\hskip-0.051in
\begin{array}{c}
		 \EIF(\wm_{\cl}; (y_i,\bx_i)) \\
		\EIF(\wbb_{1,\cl}^*; (y_i,\bx_i)) 
	\end{array}
	\hskip-0.051in \right)   =   \wbA_{\cl}^{-1} K_{\bH} \left(  \bx_i \ominus \bx\right)\, \left( y_i-\wb_{0, \cl , \bx}-\wbb_{1, \cl , \bx }^{*\tras}  (ilr(\bx_i) - ilr(\bx))\right)   \left(	\hskip-0.051in
	\begin{array}{c}
		1\\
		ilr(\bx_i) - ilr(\bx)
	\end{array}
	\hskip-0.051in
	\right)   \,,
	\label{eq:EIFb0b1_CL_i}
\end{equation*}	
where $\wbA_{\cl}=\wbA_{\cl}(\bx)$ is given in \eqref{eq:wA_CL} and $(\wb_{0, \cl , \bx},\wbb_{1,, \cl }^{*} , \bx)$ is the solution of
\begin{align*}
(\wb_{0, \cl , \bx },\wbb_{1, \cl , \bx}^{*})&=\argmin_{(b_0, \bb_1^{*})}\sum_{j=1}^n   K_{\bH} \left(  \bx_j \ominus \bx\right)\,  \left( y_j-b_0-\bb_1^{*\tras}  \left(ilr(\bx_j) - ilr(\bx)\right) \right)^2  \,,
\end{align*}
or equivalently, 
\begin{equation*}
\left(\begin{array}{c}
	\wb_{0, \cl , \bx}\\
	\wbb_{1, \cl , \bx}^{*\tras}
	\end{array} \right)= \wbA_{\cl}^{-1} 	\frac{1}{n}\sum_{j=1}^n K_{\bH} \left(  \bx_j \ominus \bx\right)\,y_j 
	  \,.
	\label{eq:estimadoreslineal_CL_i}
	\end{equation*}
	Note that $\wb_{0, \cl , \bx}= \wm_{\cl} (\bx)$, hence, for each sample point $(y_i,\bx_i)$,  the empirical influence function that this point has on  the local linear estimator $\wm_{\cl}(\bx)$ at $\bx_i$ equals  
	\begin{equation*}
\hskip-0.051in\left(\hskip-0.051in
\begin{array}{c}
		 \EIF(\wm_{\cl}(\bx_i); (y_i,\bx_i)) \\
		\EIF(\wbb_{1,\cl, \bx_i}^*; (y_i,\bx_i)) 
	\end{array}
	\hskip-0.051in \right)   =  \frac{\itK(0)\, \left( y_i-\wm (\bx_i) \right) }{\int_{ \itS^{D}} \itK\left(\left\|\bv\right\|_a\right) d \lambda_a(\bv)}   \wbA_{\cl,i}^{-1} \left(	\hskip-0.051in
	\begin{array}{c}
		1\\
		\bcero
	\end{array}
	\hskip-0.051in
	\right)   \,,
\end{equation*}
where $\wbA_{\cl,i}=\wbA_{\cl}(\bx_i)$,
	implying that it is proportional to the size of the response value.
	
 In contrast, as mentioned in Remark \ref{remark:remark32},  when considering the  local linear $M-$smoothers based on a bounded score function $\psi_{c_1}$, the influence that the point $(y_i,\bx_i)$ has on  the local linear $M-$estimator $\wm_{\eme}(\bx)$ at $\bx_i$  will depend on that of the scale estimator, meaning that it will be bounded if the scale estimator has a bounded empirical influence function. Effectively, denote as $(\wb_{0, \eme , \bx },\wbb_{1, \eme , \bx}^{*})$ a solution of \eqref{eq:estimadoreslineal} and as $\wm_{\eme}(\bx)=\wb_{0, \eme , \bx }$, the local linear $M-$smoother. Then, from \eqref{eq:IF-locallinear},  the empirical influence function that the point $(y_i,\bx_i)$ has on  the local linear $M-$estimator $\wm_{\eme}(\bx)$ at $\bx_i$ equals  
	\begin{equation}
\hskip-0.11in\left(\hskip-0.051in
\begin{array}{c}
		 \EIF(\wm_{\eme}(\bx_i); (y_i,\bx_i)) \\
		\EIF(\wbb_{1,\eme, \bx_i}^*; (y_i,\bx_i)) 
	\end{array}
	\hskip-0.051in \right)   =  \wsigma \left\{\frac{\itK(0)\, \psi_{c_1}\left(\dst\frac{\werre_i}{\wsigma }\right)}{\int_{ \itS^{D}} \itK\left(\left\|\bv\right\|_a\right) d \lambda_a(\bv)}\,  \wbA_{\eme,i}^{-1} \left(	\hskip-0.051in
	\begin{array}{c}
		1\\
		\bcero
	\end{array}
	\right) - \EIF(\wsigma; (y_i,\bx_i)) \wbA_{\eme,i}^{-1} \wbu_i\right\}
	  \,,
	  \label{eq:EIFMlocalsmooth}
\end{equation}
with    $\werre_{i}=\werre_{i,i}=y_i-\wm_{\eme}(\bx_i)$, where  $\werre_{j,i}=y_j-\wm_{\eme}(\bx_j)  - \wbb_{1, \eme , \bx_i}^{*\tras}  \left(ilr(\bx_j) - ilr(\bx_i)\right)$, while  
\begin{align*}
\wbA_{\eme,i}&=\frac{1}{n } \sum_{j=1}^n K_{\bH} \left(  \bx_j \ominus \bx_i\right)\, \psi_{c_1}^{\prime}\left(\frac{\werre_{j,i}}{\wsigma}\right)  \left(\begin{array}{c}
		1\\
		ilr(\bx_j) - ilr(\bx_i)
	\end{array}\right) \left(\begin{array}{c}
		1\\
		ilr(\bx_j) - ilr(\bx_i)
	\end{array}\right)\trasp\;,
	\\
\wbu_i & = 
\frac{1}{n \;\wsigma}\sum_{j=1}^n K_{\bH} \left(  \bx_j \ominus \bx_i\right)\,\nu_{c_1}\left(\frac{\werre_{j,i}}{\wsigma}\right)  \left(\begin{array}{c}
		1\\
		ilr(\bx_j) - ilr(\bx_i)
	\end{array}\right)\,.
		\end{align*}
The first term in \eqref{eq:EIFMlocalsmooth}, as  well as in \eqref{eq:estimadoreslineal}, is bounded when a bounded score function $\psi_{c_1}$ is used, as it is the case for both the Huber and Tukey functions. Concerning the  second term in  \eqref{eq:EIFMlocalsmooth}, if $\nu_{c_1}$ is bounded, as is the case for these two score functions, the empirical influence function will remain bounded when employing a robust scale, such as the one defined in \eqref{eq:Sescala} (see Section \ref{sec:IF-auxiliares}). This confirms the well--known property in location-scale models and linear regression ones that the choice of a preliminary robust scale estimator is crucial for achieving robust estimators. A significant distinction between the empirical influence function and the influence function defined by \citet{hampel:1974} is noteworthy here.  In location or linear regression models, when $\psi_{c_1}$ is an odd function and the errors $\epsilon_i$ have a symmetric distribution, the   influence function of the  functional related to the location or regression estimators does not depend on the choice of scale estimator used, as pointed out by \citet{huber:ronchetti:2009}. Thus, the well-documented lack of robustness of location estimators that use as preliminary scale estimator the standard deviation does not manifest when computing the influence function.  The approach of considering empirical influence functions emphasizes the importance of using robust initial estimators before computing the final local $M-$smoothers. 
\end{remark}

\section{Empirical influence function of the auxiliary estimators}{\label{sec:IF-auxiliares}}

\subsection{Empirical influence function of the global scale estimator}{\label{sec:IF-scale}}
In this section, we aim to derive the empirical influence function of the global $M-$scale defined through \eqref{eq:Sescala}, since the expressions given in \eqref{eq:IF-localconstant} and \eqref{eq:IF-locallinear} show that the empirical influence function of the robust regression estimators of $m(\bx)$ depend on that of the scale used to size the residuals.

The result is given in terms of the influence function of the initial estimator $\wtm_{\ini}$, that will be denoted simply $\wtm$  to avoid burden notation.

\begin{proposition}{\label{prop:IF-S-est}}
Let $\wtm$ be an initial robust regression estimator such that $\EIF(\wtm(\bx ),(y_0,\bx_0)) $ exists.  Assume that  $\rho_{c_0} $ is a  $\rho-$function  satisfying \ref{ass:rho} and \ref{ass:psi}.  Denote $\chi_{c_0}(t)= t\, \psi_{c_0}(t)$, where   $\psi_{c_0}$ stands for the first derivative of $\rho_{c_0}$.  Then,  for the  $M-$scale  estimator $\wsigma$   defined in \eqref{eq:Sescala}, we have that
$\EIF(\wsigma,(y_0,\bx_0))= \wsigma\;  \wv/\ww$,
where
\begin{align*}
\wv &=  \rho_{c_0} \left(\frac{y_0-\wtm(\bx_0)}{\wsigma}\right) -b - \frac{1}{n\, { \wsigma}} \sum_{i=1}^n   \psi_{c_0}\left(\frac{y_i-\wtm(\bx_i)}{\wsigma}\right)  \EIF(\wtm(\bx_i),(y_0,\bx_0))\;,
\\
\ww &=  \dst\frac{1}{n} \sum_{i=1}^n \chi_{c_0}\left(\frac{y_i-\wtm(\bx_i)}{\wsigma}\right)\,,
\end{align*}
 and $b$ is the constant in \eqref{eq:Sescala}.
\end{proposition}

Proposition \ref{prop:IF-S-est} shows that to achieve robustness the scale estimator needs to be computed using a bounded $\rho-$function, as it is well known. It also states that in order to obtain scale estimators with bounded empirical influence, the initial regression estimator  $\wtm$ should be resistant to atypical observations to ensure that $\EIF(\wtm(\bx_i),(y_0,\bx_0))$ will remain bounded when $|y_0|$ increases.

	\subsection{Empirical influence function of a smoothed local median}{\label{sec:IF-SMOOTH-median}}
To compute the preliminary scale estimator, the practitioner needs to have at hand a robust initial estimator of the regression function $\wtm_{\ini}(\bx)$. The usual choice is to take $\wtm_{\ini}(\bx)$ as the median of the empirical conditional distribution function $\wF(y|\bX=\bx) = \sum_{i=1}^n w_{i}(\bx) \indica_{(-\infty,y]}(y_i)   $, where $ w_{i}(\bx)$  are defined in \eqref{eq:nucleo}. 

However,  due to the lack of continuity of  $\wF(y|\bX=\bx)$,  the empirical influence function of   this estimator cannot be computed. A simple alternative is  to consider a smoothed conditional empirical distribution defined via integrated kernels. For that purpose, recall that $\itJ$ is an integrated kernel if  $\itJ(t)= \int_{-\infty}^t J(u) \, du$ with  $J:\real \to \real$ a positive, continuous and even kernel function with $\int J(u) \, du=1$. A typical example  is given by the choice  $\itJ(t)=\Phi$, the normal distribution function.    

 Integrated kernel estimators for the distribution function of a random variable have been introduced in \citet{Nadaraya:1964}, who also defined quantile estimators from them. \citet{Azzalini:1981} derived second order properties of these estimators which have been extensively considered since then,  in particular to define smoothed ROC curves, see for instance,  \citet{lloyd:1998}, \citet{jokiel:pulit:2013}   and \citet{pulit:2016}. In the context of nonparametric regression, smoothed conditional empirical distribution functions  using integrated kernels were  defined in \citet{Hansen:2004} and later  considered by \citet{Seknewna:etal:2018}  to define a smoothed conditional scale function estimator.  

 Hence, we consider as  initial estimator $\wtm_{\ini}(\bx)$   the median $\wtm_{\med} (\bx)$ of the smoothed conditional empirical distribution   defined using the integrated kernel $\itJ$ as 
\begin{equation*}
\wtF(y|\bX=\bx)  = \sum_{i=1}^n w_{i}(\bx) \;  \itJ\left(\frac{y-y_i}{g}\right) \,,
\end{equation*}
where $g$ is the smoothing parameter.
 With the considered assumptions on $\itJ$,   $\wtF(y|\bX=\bx) $ is a  strictly increasing     and continuously differentiable function of  $y$. Hence, its median is unique and satisfies
$$\wtF( \wtm_{\med}(\bx)|\bX=\bx) = \frac{1}{2}\,.$$
 Furthermore,  with a wider perspective, for any $0 < \alpha < 1$,  any quantile of the conditional distribution function of $Y$ given $\bX=\bx$, denoted  $F(y|\bX=\bx)$,    may estimated by  the $\alpha-$quantile of the smoothed conditional empirical distribution as the unique value $\wqu(\bx, \alpha)$ such that
$$\wtF( \wqu(\bx, \alpha)|\bX=\bx) = \alpha\,.$$
Thus,  the median corresponds to the case $\alpha=1/2$. The function $\wqu(\bx, \alpha)$ provides an estimator for the conditional $\alpha-$quantile function $q(\bx,\alpha)$, that is, for the  $\alpha-$quantile of $F(\cdot|\bX=\bx)$. 

Note that $\wtF(y|\bX=\bx) =  \wG(y,\bx)/{\wefe(\bx)}$, where
\begin{align*}
 \wG(y,\bx)  = \dst \frac 1n \sum_{i=1}^n K_{\bH} \left(  \bx_i \ominus \bx\right) \itJ\left(\dst\frac{y-y_i}{g}\right)\qquad \mbox{and} \qquad 
\wefe(\bx) & = 
 \dst \frac 1n\sum_{j=1}^n   K_{\bH} \left(  \bx_j \ominus \bx\right) \,.
 \end{align*}
 From now on, to avoid burden notation, we will denote $\wqu(\bx)=\wqu(\bx, \alpha)$.  Then,  $\wqu(\bx)$ solves
\begin{equation}
\wG(\wqu(\bx),\bx)=  \alpha\,\wefe(\bx)\,,
\label{eq:quantile}
\end{equation}
and, focusing on the local median, we have that $\wtm_{\med}(\bx)=\wqu(\bx, 0.5)$ and solves $
	\wG(\wtm_{\med}(\bx),\bx)=  1/2 \,\wefe(\bx)$. 
 
  In the following proposition we derive the empirical influence function  of any  quantile of the smoothed empirical conditional distribution.
 
\begin{proposition}{\label{prop:IFlocalquantile}}
Given for any $0 < \alpha < 1$, let $\wqu(\bx)$ be the $\alpha-$quantile of the smoothed empirical distribution $\wtF(\cdot|\bX=\bx)$. Then, we have that 
\begin{equation}
\label{eq:expressionIF-quantile}
\EIF(\wqu; (y_0,\bx_0)) 
 =   \frac{  K_{\bH} \left(  \bx_0 \ominus \bx\right)    \left\{\dst \alpha-  \itJ\left(\dst\frac{\wqu(\bx)-y_0}{g}\right) 
\right\} }{ {\dst \frac{1}{n\, g} \sum_{i=1}^n K_{\bH} \left(  \bx_i \ominus \bx\right)  J\left(\dst\frac{\wqu(\bx)-y_i}{g}\right)   } }\;.
\end{equation}
\end{proposition}

From the above proposition we get the EIF of the local median as stated in the next corollary.

\begin{corollary}{\label{prop:IFlocalmedian}}
	Let $\wtm(\bx)$ be the median of the smoothed empirical distribution $\wtF(\cdot|\bX=\bx)$. Then, we have that
	\begin{equation}
	\label{eq:expressionIF-mediana}
	\EIF(\wtm_{\med}; (y_0,\bx_0)) 
	=   \frac{  K_{\bH} \left(  \bx_0 \ominus \bx\right)    \left\{\dst \frac{  1  }{  2   }-  \itJ\left(\dst\frac{\wtm(\bx)-y_0}{g}\right) 
		\right\} }{ {\dst \frac{1}{n\, g} \sum_{i=1}^n K_{\bH} \left(  \bx_i \ominus \bx\right)  J\left(\dst\frac{\wtm(\bx)-y_i}{g}\right)   } }\;.
\end{equation}
\end{corollary}
 
\begin{remark}{\label{remark:remark41}}
 With the above results we can compute the $\EIF$ of the preliminary robust scale estimator. Indeed,  note that in the expression of $\EIF(\wsigma,(y_0,\bx_0))$, the empirical influence function of the initial regression estimator evaluated at each sample point $\bx_i$ is used. From equation  \eqref{eq:expressionIF-mediana} we obtain that
$$\EIF(\wtm_{\med}(\bx_i); (y_0,\bx_0)) 
 =   \frac{  K_{\bH} \left(  \bx_0 \ominus \bx_i\right)    \left\{\dst \frac{  1  }{  2   }-  \itJ\left(\dst\frac{\wtm(\bx_i)-y_0}{g}\right) 
\right\} }{ {\dst \frac{1}{n\, g} \sum_{\ell=1}^n K_{\bH} \left(  \bx_\ell \ominus \bx_i\right)  J\left(\dst\frac{\wtm(\bx_i)-y_\ell}{g}\right)   } }\;,
$$
so, if the   median of the smoothed empirical distribution is used as initial estimator to compute the global scale, we get that
\begin{align*}
\EIF(\wsigma,(y_0,\bx_0))&= \frac{\wsigma}{\dst\frac{1}{n} \sum_{i=1}^n \chi_{c_0}\left(\frac{y_i-\wtm(\bx_i)}{\wsigma}\right)}\; 
\Biggl\{\rho_{c_0} \left(\frac{y_0-\wtm(\bx_0)}{\wsigma}\right) -b  
\\
&   - \frac{1}{n\, { \wsigma}} \sum_{i=1}^n   \psi_{c_0}\left(\frac{y_i-\wtm(\bx_i)}{\wsigma}\right)   \frac{  K_{\bH} \left(  \bx_0 \ominus \bx_i\right)    \left[\dst \frac{  1  }{  2   }-  \itJ\left(\dst\frac{\wtm(\bx_i)-y_0}{g}\right) 
\right] }{ {\dst \frac{1}{n\, g} \sum_{\ell=1}^n K_{\bH} \left(  \bx_\ell \ominus \bx_i\right)  J\left(\dst\frac{\wtm(\bx_i)-y_\ell}{g}\right)   } }
 \Biggr\} \,.
\end{align*}
\end{remark}

\section{Numerical experiment}
\begin{figure}[ht!]
	\begin{center}
	 		 \includegraphics[scale=0.4]{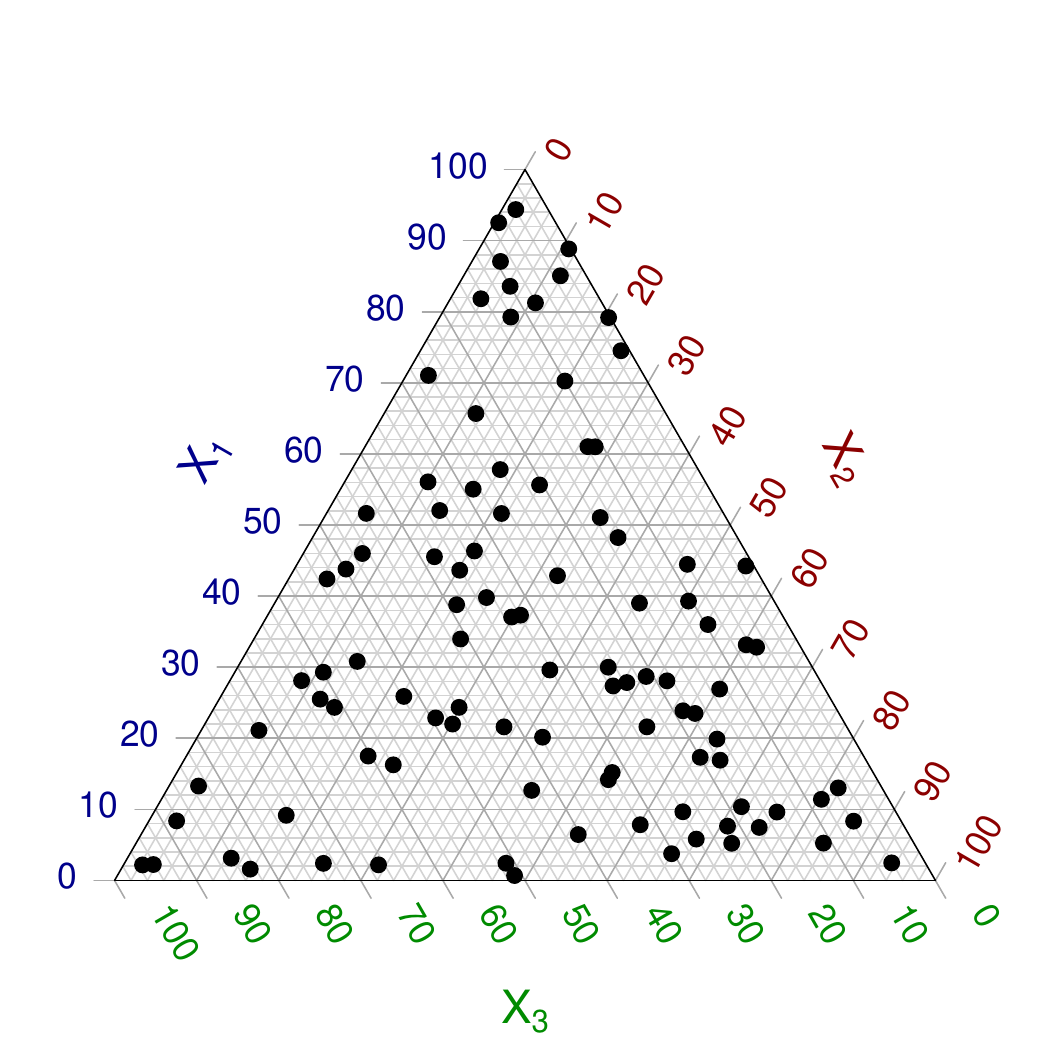}  
	\end{center} 	
 \vskip-0.3in
 \caption{Generated data $\bx_i$, $1\le i\le n$, when $\balfa=(1,1,1)\trasp$. }  
 \label{fig:datos}
\end{figure}

{\label{sec:numericalstudy}}
We carried out a numerical experiment to  illustrate  the sensitivity of the estimators to anomalous observations. We considered a synthetic data set with covariates on the simplex and a real continuous response related through   the   homoscedastic regression model   
$ Y=m(\bX)+\sigma \epsilon\,,$  
where $\bX \in\itS^3$, $\sigma =1$, $m(\bx)=\sin\left(\langle \bx, \bb \rangle_{a}\right)$ and   $\bb= (0.0592, 0.71942, 0.2214)\trasp$. We generated a sample of size $n=100$, $\left\{(y_i, \bx_i ) \right\}_{i=1}^n$, with  covariates $\bx_i$ independent of the errors $\epsilon_i$. The covariates distribution was taken as a   Dirichlet distribution with parameter  $\balfa=(1, 1, 1)\trasp$  that covers uniformly the simplex (see Figure \ref{fig:datos}), and the errors   have a standardized normal distribution, i.e., $\epsilon_i\sim N(0,1)$.

We computed the empirical influence function of  the classical local constant and local linear estimators based on least squares introduced in \citet{Marzio:etal:2015} and that of their robust counterparts based on   a bounded loss function.  For the robust estimators, we  first compute the $M-$scale estimator defined as the solution of  \eqref{eq:Sescala} choosing as loss function $\rho_{c_0}$, the  Tukey's bisquare function with tuning constants $c_0= 1.54764$ and $b = 1/2$. The considered local $M-$smoother  and local linear one  correspond to selecting as  $\rho_{c_1}$ the Tukey's bisquare function with tuning constant    $c_1=4.685$ and the expressions of the empirical influence function were computed using these loss functions. For the local smoothed median, we took $\itJ=\Phi$ and $g=0.1$.

In all cases, we chose  as bandwidth matrix    $\bH=2\, \identidad_{D-1}$ and the  Gaussian  kernel $\itK( x )= \exp(-x^2)$ to define $K$ as in \eqref{eq:nucleoitK}.

The expressions of the empirical influence function given in \eqref{eq:IF-localconstant}, \eqref{eq:IF-locallinear} and in Propositions   \ref{prop:IF-localconstant}   and    \ref{prop:IF-locallinear}  show that the largest effect on the estimators will be attained when $\bx=\bx_0$,  since $\itK$ has its maximum at $0$. For that reason we computed for all regression estimators the empirical influence function of $\wm(\bx_0)$ at  a grid of values  $(y_0,\bx_0)$ varying $\bx_0$ and $y_0$.

\begin{figure}[ht!]
	\begin{center}
	 		 \includegraphics[scale=0.4]{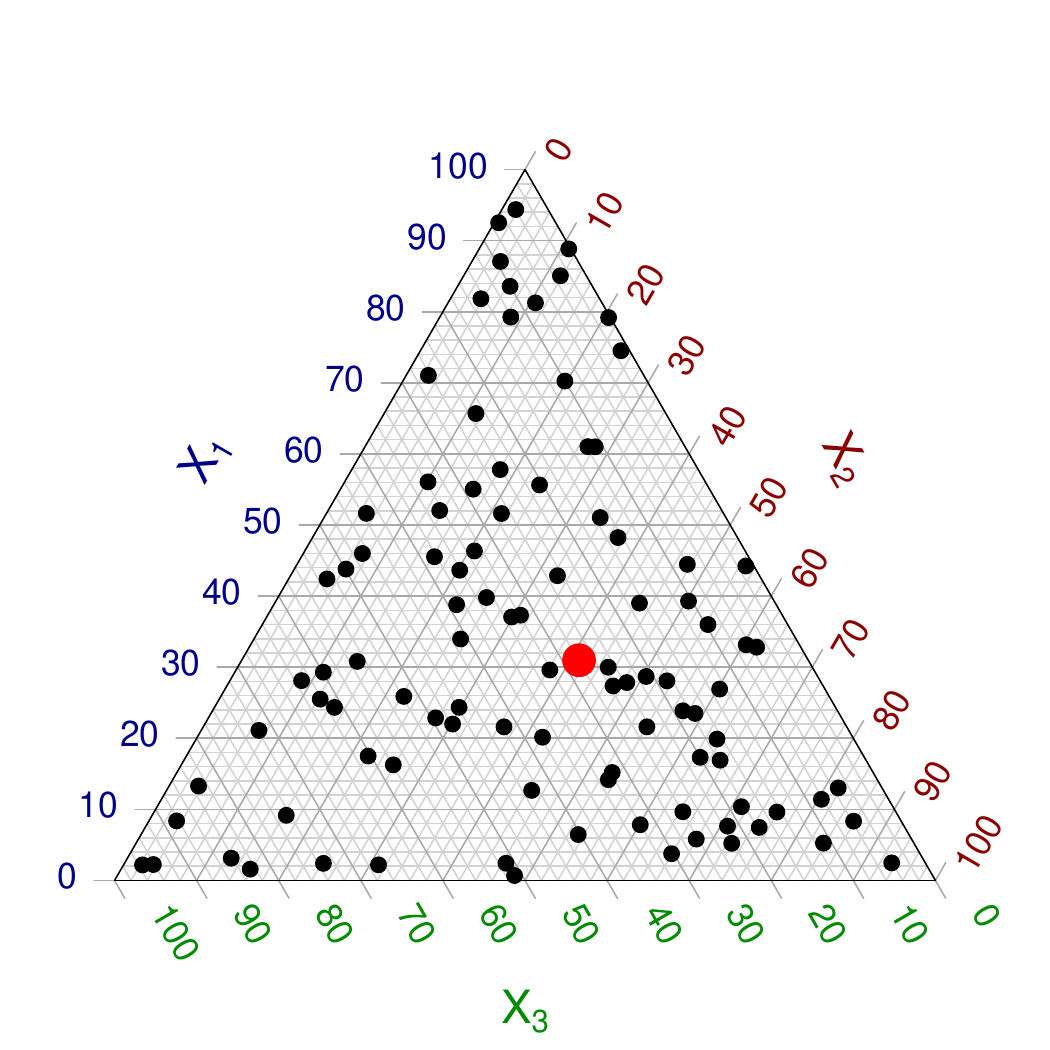}  
	\end{center} 	
\vskip-0.3in
 \caption{Generated data $\bx_i$, $1\le i\le n$, when $\balfa=(1,1,1)\trasp$ and point $\bx_0$ in red. }  
 \label{fig:datos-puntox0}
\end{figure}

To provide plots of these $\EIF$, we first fixed $\bx_0$ and we computed $\EIF\left(\wm(\bx_0); (y_0,\bx_0)\right)$ at   an equidistant grid  of values $y_0$ of  size $41$ between $-20$ and $20$.   The point $\bx_0$ was chosen such that $ilr(\bx_0)= (0.2,-0.2)\trasp$,  leading to a point almost at the center of the ternary diagram, as shown in Figure \ref{fig:datos-puntox0}.

\begin{figure}[ht!]
	\begin{center}
	\begin{tabular}{cc}
	(a) & (b)\\[-3ex]
	 		 \includegraphics[scale=0.4]{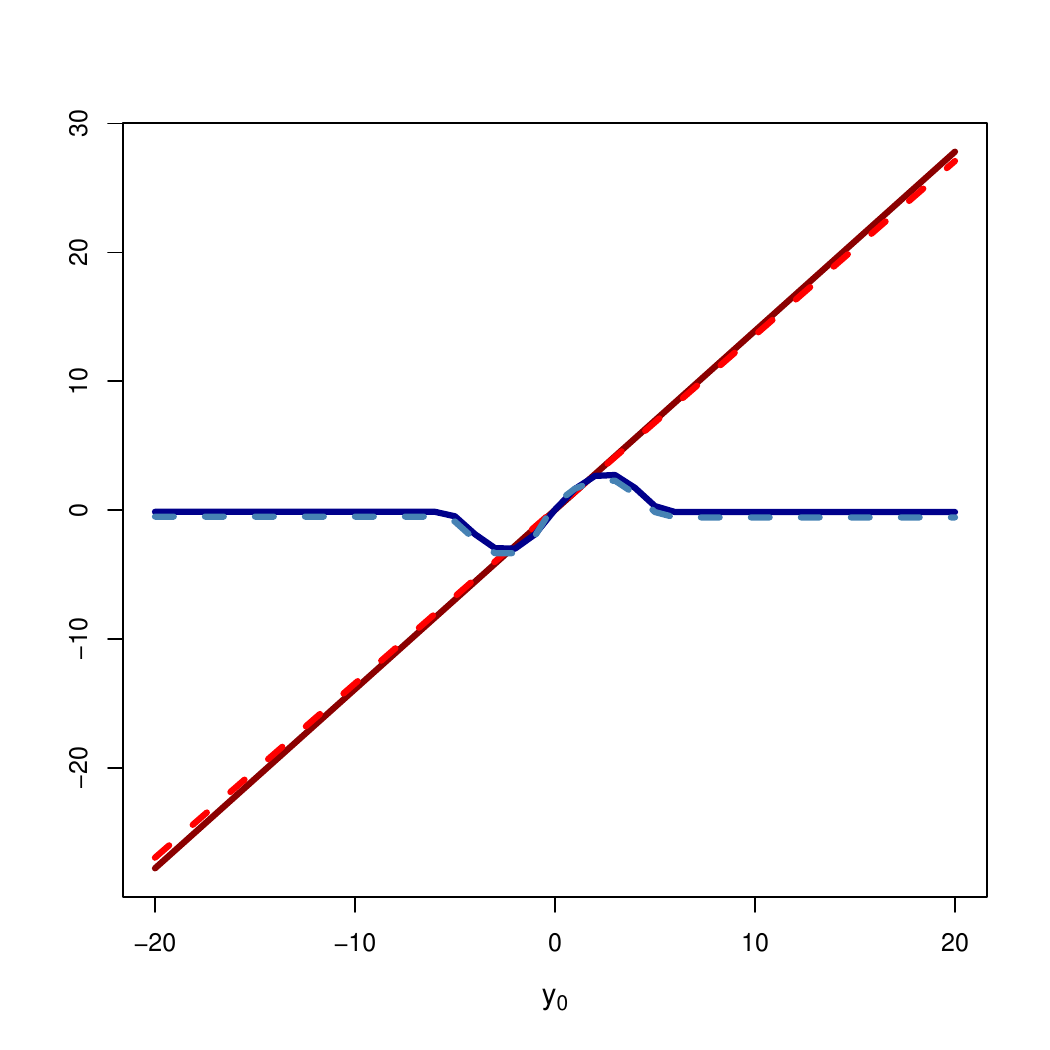}  
	 		 & 
	 		 \includegraphics[scale=0.4]{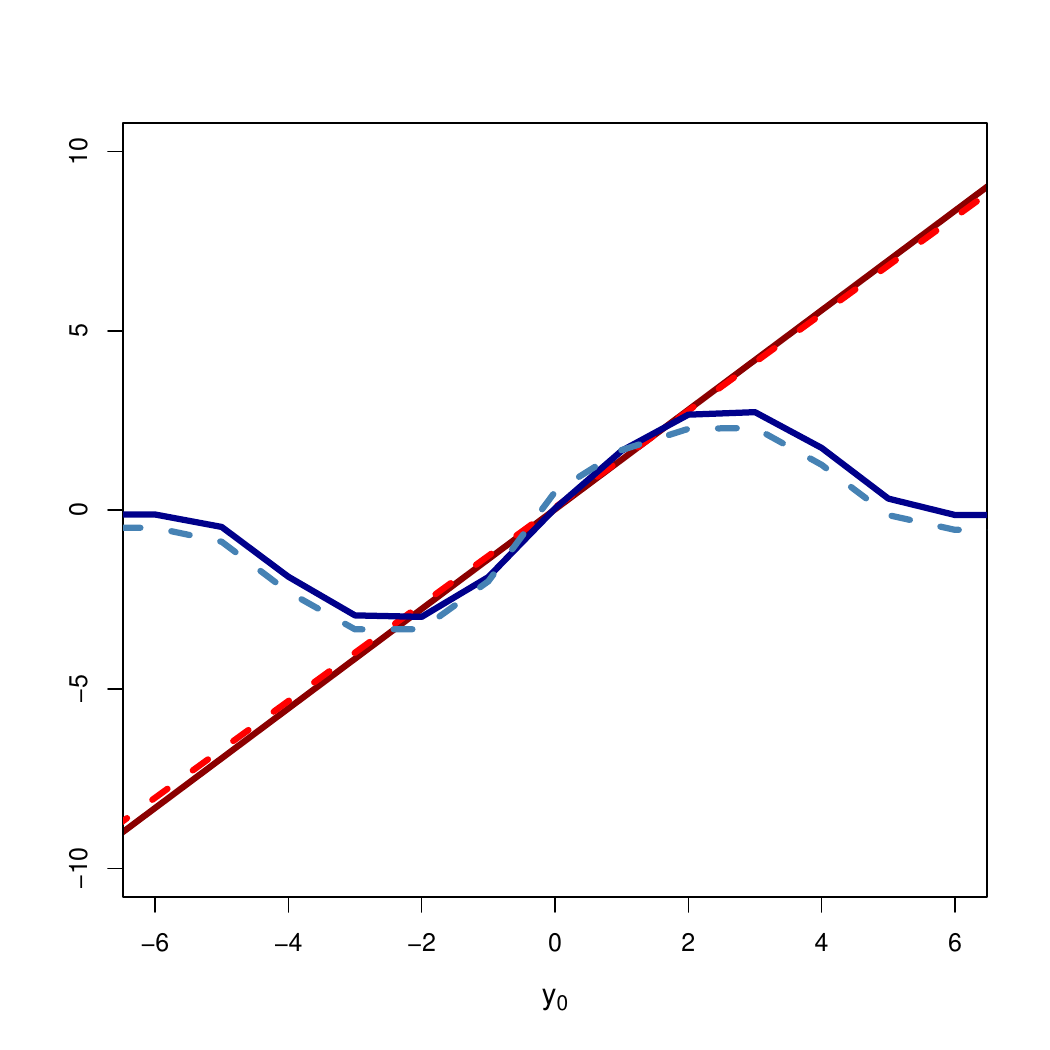}  
	 \end{tabular}
	 \end{center} 	
\vskip-0.3in
 \caption{$\EIF\left(\wm(\bx_0); (y_0,\bx_0)\right)$ when  $ilr(\bx_0)= (0.2,-0.2)\trasp$.  The red and blue lines correspond to the classical and robust procedures, while we display in solid lines the local constant smoothers and with dashed lines the local linear ones. The plot in (b) corresponds to a reduced range   of $y_0$.}  
 \label{fig:EIF-x0fijo}
\end{figure}

Figure \ref{fig:EIF-x0fijo} displays the $\EIF\left(\wm(\bx_0); (y_0,\bx_0)\right)$ for the classical and robust smoothers  for the chosen value of $\bx_0$. To see the effect of mild outliers, the right panel depicts the empirical influence function on a reduced range of  the contaminating points $y_0$, more precisely,   values of $y_0$ between $-6$ and $6$. As expected, since the quadratic loss and its derivative are unbounded  the empirical influence function of the classical smoothers explode for large values of $y_0$, while for the robust $M-$smoothers the $\EIF$ is close to 0 for values of $y_0$ with absolute value larger than 6. When $y_0\in [-2,2]$, both the classical and robust methods present the same sensitivity to the introduced contamination with values varying in the interval $[-3.3,2.8]$. When $2<|y_0|\le 5$ the empirical influence function of the robust local $M-$ smoother and of the robust local linear one become  re-descendant to attain a value close to $0$.

\begin{figure}[ht!]
	\begin{center}
	\begin{tabular}{cc}
	(a) & (b)\\
	 		 \includegraphics[scale=0.4]{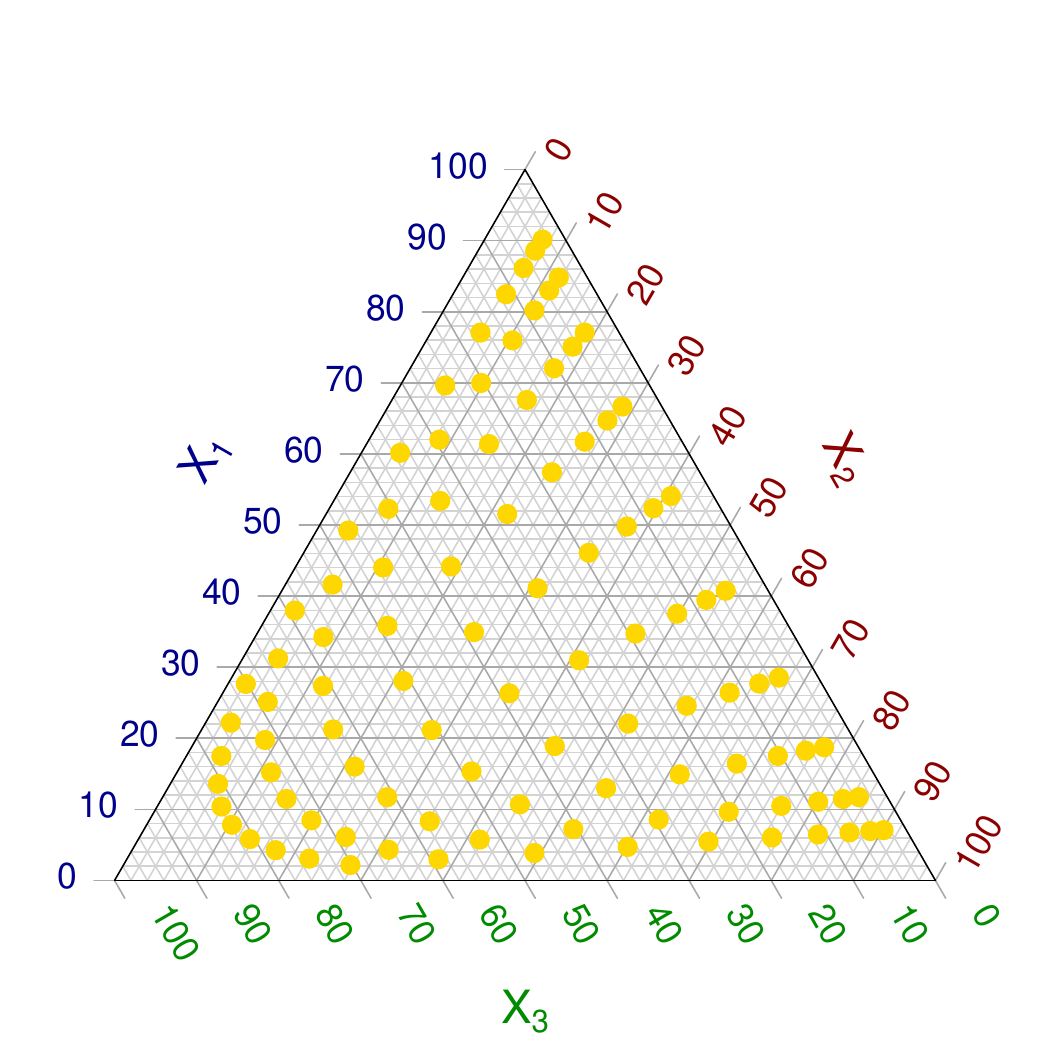}  &
	 		 \includegraphics[scale=0.4]{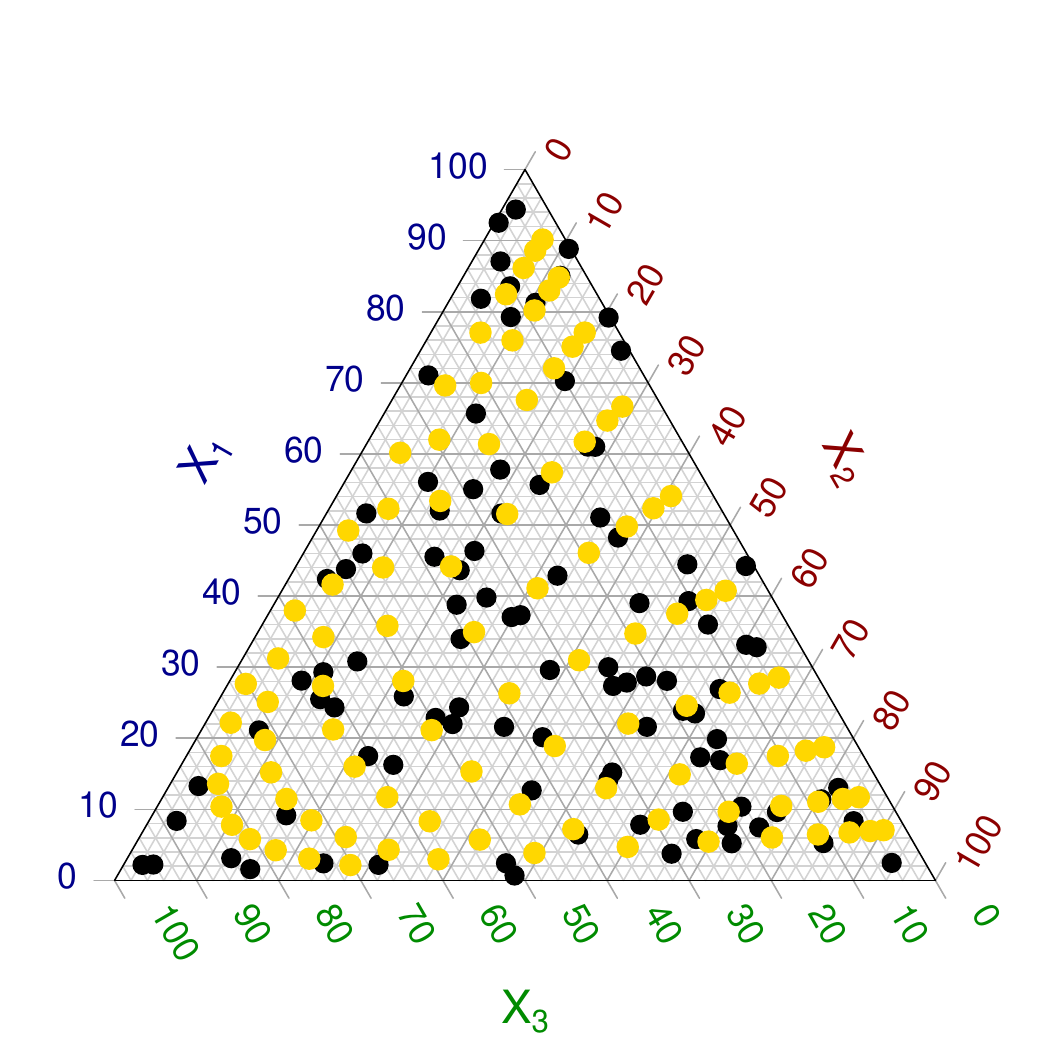}
	 		 \end{tabular}
	\end{center} 	
 \vskip-0.3in
 \caption{(a) Grid of points $\bx_0$ where the $\EIF$ is computed. (b) Generated data $\bx_i$, $1\le i\le n$, when $\balfa=(1,1,1)\trasp$ in black and grid of points $\bx_0$ in gold. }  
 \label{fig:datos-puntosx0}
\end{figure}

We also compute the empirical influence functions for a fixed $y_0$ varying $\bx_0$. We chose $y_0=2,3,4,4.5,5,5.5,6,8,10$ and $20$. To define the  possible values for $\bx_0$, we  selected  two equidistant grids of length 10 between $-1.8$ and $1.8$. Denote these grids $\{a_j\}_{j=1}^{10}$ and $\{b_j\}_{j=1}^{10}$ and define the grid of points $\bx_0$ such that, for each $j,\ell$, $ilr(\bx_{0,j,\ell})=(a_j,b_\ell)\trasp$, leading to a grid of size $100$. The left and right panels in Figure  \ref{fig:datos-puntosx0} display the obtained grid of points $\bx_0$ and the grid with the generated data points in black, respectively.

Figure \ref{fig:varioy0}   depicts  the $\EIF\left(\wm(\bx_0); (y_0,\bx_0)\right)$ for the selected values of $y_0$ in the ternary diagram. The grid of points $\bx_0$ is displayed in gold in the ternary. These plots  illustrate  the different effects that   vertical outliers have depending on the value $\bx_0$ and $y_0$. It is worth noticing that for all values of $y_0$ the $\EIF$ of the local mean and the local linear estimators have similar shapes even when the range is different. In contrast, the surface related to the robust estimators  look unlike    their classical counterparts when the values of $y_0$ are larger or equal than $4.5$.  Moreover, the two robust estimators also present   different features  between them. The plot of the local $M-$smoother suggests that, when $y_0=2$    the robust method perform similarly in bias as the classical counterpart, besides the shape of the surfaces related to the robust and classical methods are similar when $y_0=3$ and 4, even when for the former,  that is, for the robust procedures,  the range  of the $\EIF$  is smaller. In contrast, a change of shape is observed from $y_0=4.5$.  In fact, the bias measured through the $\EIF$  is considerably reduced and starts to take negative values from $y_0=5$ on.  For values of $y_0$ larger than $6$  the surfaces of the $M-$smoother and local linear $M-$smoother are stable showing the same pattern independently of $y_0$. In particular, for the $M-$smoother the bias, even when small, is always negative, while for the linear $M-$smoother the $\EIF$ takes positive and  negative   values according to the position in the ternary of the compositions. For large values of $x_3$ the $\EIF$ is negative and so a negative bias is expected, while for small values of $x_3$ combined with large values of $x_2$ the $\EIF$ of the local linear $M-$smoother becomes positive, when $y_0\ge 6$. Figures S.1 to S.10 in file \url{
https://drive.google.com/file/d/1P71hffDTbZEq65-FLy10c1-O6ZsNiWz5/view?usp=sharing} display the surfaces from different viewpoints to visualize the vertical outlier effect according to the position of $\bx_0$ in the ternary plot.
 
 \begin{figure}[ht!]
             \hskip-1.3in  \animategraphics[controls,width=1.5\linewidth,buttonsize=1.2em]{3}{VARIO_y0}{0}{10}
                \caption{Surface plots of the empirical influence function as the vertical outlier varies.}
    \label{fig:varioy0}        
 \end{figure}

Table \ref{tab:summaryEIF} presents for each of the selected values of $y_0$ the maximum and minimum of the empirical influence function of $\wm(\bx_0)$ at $(y_0,\bx_0)$ over the selected grid of size $100$ of points $\bx_0$ in the ternary.  Note that since $\max_{\bx_0}(|\EIF| )=\max(\max_{\bx_0}( \EIF  ), |\min_{\bx_0}( \EIF  )|)$, in some situations the maximum value of the $|\EIF|$ over the grid equals $-\min_{\bx_0}( \EIF  )$, meaning that, in such situations, the worst effect on the estimators of the vertical outlier will correspond to a  negative bias.  The obtained results show the  harmful effect that vertical outliers may have on the classical estimators a fact already  exemplified  in Figure \ref{fig:EIF-x0fijo} for a fixed value $\bx_0$. However, unlike  Figure \ref{fig:EIF-x0fijo} where the behaviour of the empirical influence functions related to the local mean and local linear estimator is quite similar, the maximum and minimum over the selected grid of points, show that the  impact  of the  vertical  outlier $y_0$ is worst for the local linear estimator then for the local mean. This fact was already visible in Figure \ref{fig:varioy0}.

\begin{table}[ht]
\centering
\begin{tabular}{|c|crrrr|}
  \hline
  & & \multicolumn{2}{c}{Classical Estimator} & \multicolumn{2}{c|}{Robust Estimator}\\
  &  $y_0$ & Local Mean & Local Linear & Local  & Local linear  \\ 
  & & & & $M-$smoother & $M-$smoother \\ 
  \hline
 $ \max_{\bx_0}(  \EIF )$ & 2   & 5.79 & 36.27 & 5.27 & 37.22 \\ 
 $ \min_{\bx_0}( \EIF )$ & 2    & 2.77 & 2.80 & 2.23 & 2.65 \\ 
   \hline
 $ \max_{\bx_0}(  \EIF )$ & 3   & 8.37 & 49.68 & 5.06 & 32.37  \\ 
 $ \min_{\bx_0}( \EIF )$ & 3   & 4.12 & 4.18 & 2.26 & 2.70 \\ 
   \hline  
 $ \max_{\bx_0}(  \EIF )$ & 4   & 10.95 & 63.08 & 2.97 & 23.60 \\ 
 $ \min_{\bx_0}( \EIF )$ & 4   & 5.47 & 5.57 & 1.20 & 1.64 \\ 
   \hline
 $ \max_{\bx_0}(  \EIF )$ & 4.5   & 12.24 & 69.78 & 1.73 & 15.96 \\ 
 $ \min_{\bx_0}( \EIF )$ & 4.5   & 6.15 & 6.27 & 0.43 & 0.88 \\ 
   \hline
 $ \max_{\bx_0}(  \EIF )$ & 5   & 13.54 & 76.48 & 0.54 & 7.93  \\ 
 $ \min_{\bx_0}( \EIF )$ & 5   &  6.82 & 6.96 & -0.38 & -1.23 \\ 
   \hline
 $ \max_{\bx_0}(  \EIF )$ & 5.5   & 14.83 & 83.18 & -0.26 & 1.64 \ \\ 
 $ \min_{\bx_0}( \EIF )$ & 5.5    & 7.50 & 7.66 & -0.87 & -2.39  \\ 
   \hline
 $ \max_{\bx_0}(  \EIF )$ & 6   & 16.12 & 89.89 & -0.37 & 0.29 \\ 
 $ \min_{\bx_0}( \EIF )$ & 6   & 8.17 & 8.35 & -0.87 & -2.39 \\ 
   \hline
 $ \max_{\bx_0}(  \EIF )$ & 8    & 21.28 & 116.69 & -0.37 & 0.29 \\ 
 $ \min_{\bx_0}( \EIF )$ & 8   & 10.87 & 11.13 & -0.87 & -2.39 \\ 
   \hline
 $ \max_{\bx_0}(  \EIF )$ & 10   &  26.44 & 143.50 & -0.37 & 0.29\\ 
 $ \min_{\bx_0}( \EIF )$ & 10   &  13.58 & 13.91 & -0.87 & -2.39 \\ 
   \hline
 $ \max_{\bx_0}(  \EIF )$ & 20  & 52.25 & 277.53 & -0.37 & 0.29 \\ 
 $ \min_{\bx_0}( \EIF )$ & 20  & 27.08 & 27.80 & -0.87 & -2.39 \\ 
   \hline
\end{tabular}
\caption{Summary measures for $\EIF\left(\wm(\bx_0); (y_0,\bx_0)\right)$, for different values of $y_0$.} 
 \label{tab:summaryEIF}
\end{table}

\small
\section*{Acknowledgement}
 This research   was partially supported by Grants 20020220200037\textsc{ba} from the Universidad de Buenos Aires, Argentina. 

\normalsize

\setcounter{section}{0}
	\renewcommand{\thesection}{\Alph{section}}
	
	\setcounter{equation}{0}
	\renewcommand{\theequation}{A.\arabic{equation}}

\section{Appendix: Proofs}{\label{sec:appendix}}


\begin{proof}[Proof of Proposition \ref{prop:IF-localconstant}]
Let $(y_0,\bx_0)$  be the contaminating point and let $P_{n,\delta}$ be the empirical measure giving mass  $(1-\delta)/{n}$
to each $(y_i,\bx_i)$, $ 1\leq i\leq n$,  and  $\delta$ to the observation $(y_0,\bx_0)$. Denote $\wsigma_\delta$ the scale estimator computed with this enlarged  sample and  $\wm_{\delta}(\bx)=\wa_{\delta}$ the  estimator  obtained with the contaminated sample where we avoid the dependence on $(y_0,\bx_0)$ to lighten the notation. Then,
   we have 
$$\EIF(\wm;(y_0,\bx_0))=\EIF(\wa; (y_0,\bx_0))=\lim_{\delta\to 0} \frac{\wa_\delta -\wa}{\delta}\;.
$$
From \eqref{eq:ceroMsmooth}, we get
\begin{align}
	0 & =  \frac{(1-\delta)}{n}\sum_{i=1}^n  K_{\bH} \left(  \bx_i \ominus \bx\right)\, \psi_{c_1}\left(\frac{y_i-\wa_{\delta}}{\wsigma_\delta}\right) +{\delta}\;K_{\bH} \left(  \bx_0 \ominus \bx\right)\psi_{c_1}\left(\frac{y_0-\wa_\delta}{\wsigma_\delta}\right) \nonumber \\
	& =  \frac{1}{n}\sum_{i=1}^n  K_{\bH} \left(  \bx_i \ominus \bx\right)\, \psi_{c_1}\left(\frac{y_i-\wa_{\delta}}{\wsigma_\delta}\right) +{\delta}\left\{K_{\bH} \left(  \bx_0 \ominus \bx\right)\psi_{c_1}\left(\frac{y_0-\wa_\delta}{\wsigma_\delta}\right)-\frac{1}{n}\sum_{i=1}^n  K_{\bH} \left(  \bx_i \ominus \bx\right)\, \psi_{c_1}\left(\frac{y_i-\wa_{\delta}}{\wsigma_\delta}\right)\right\} \,.
	\label{eq:defaeps}
\end{align}
Thus, differentiating  \eqref{eq:defaeps} with respect to $\delta$ and evaluating at $\delta=0$, we get   
\begin{align*}
	0 &=   
	K_{\bH} \left(  \bx_0 \ominus \bx\right)\psi_{c_1}\left(\frac{y_0-\wa}{\wsigma}\right)  - \frac{1}{n}\sum_{i=1}^n  K_{\bH} \left(  \bx_i \ominus \bx\right)\, \psi_{c_1}\left(\frac{y_i-\wa}{\wsigma}\right)\\
	& +
	\frac{1}{n} \sum_{i=1}^n  K_{\bH} \left(  \bx_i \ominus \bx\right)\, \psi^{\prime}_{c_1}\left( \frac{y_i-\wa}{\wsigma}\right)
	\left[\,-\,\frac{\EIF(\wa; (y_0,\bx_0))  \wsigma + (y_i-\wa) \EIF(\wsigma; (y_0,\bx_0))}{\wsigma^2}   \right] \,.
\end{align*}
Then, using \eqref{eq:ceroMsmooth} and that $\nu_{c_1}(t)=t\, \psi_{c_1}^{\prime}(t)$, we obtain
\begin{align*}
	0 &=   
	K_{\bH} \left(  \bx_0 \ominus \bx\right)\psi_{c_1}\left(\frac{y_0-\wa}{\wsigma}\right)  
		 \,-\EIF(\wsigma; (y_0,\bx_0))  \frac{1}{\wsigma} \frac{1}{n} \sum_{i=1}^n  K_{\bH} \left(  \bx_i \ominus \bx\right) \nu_{c_1}\left( \frac{y_i-\wa}{\wsigma}\right) \\
	& \,-\, \EIF(\wa; (y_0,\bx_0))  \frac{1}{\wsigma} 
	\frac{1}{n} \sum_{i=1}^n  K_{\bH} \left(  \bx_i \ominus \bx\right)\, \psi^{\prime}_{c_1}\left( \frac{y_i-\wa}{\wsigma}\right)
     \,.
\end{align*}
Hence,
\begin{align*}
 	\EIF(\wa;(y_0,\bx_0)) \frac{1}{n} \sum_{i=1}^n  K_{\bH} \left(  \bx_i \ominus \bx\right)\, \psi^{\prime}_{c_1}\left( \frac{y_i-\wa}{\wsigma}\right) & = \wsigma\, K_{\bH} \left(  \bx_0 \ominus \bx\right)\psi_{c_1}\left(\frac{y_0-\wa}{\wsigma}\right)  
		 \\
		 &\,-\EIF(\wsigma; (y_0,\bx_0))    \frac{1}{n} \sum_{i=1}^n  K_{\bH} \left(  \bx_i \ominus \bx\right) \nu_{c_1}\left( \frac{y_i-\wa}{\wsigma}\right) \;,
\end{align*}
which leads to the desired result.
\end{proof}


\begin{proof}[Proof of Proposition \ref{prop:IF-locallinear}]
Let $(y_0,\bx_0)$  be the contaminating point. As above, $P_{n,\delta}$ stands for the empirical measure that gives mass  $({1-\delta})/{n}$
to each $(y_i,\bx_i)$, $ 1\leq i\leq n$,  and  $\delta$ to the observation $(y_0,\bx_0)$. Denote $\wsigma_\delta$ the scale estimator computed with this enlarged  sample and $\wb_{0,
  \delta}$ the   regression  estimator obtained  for this new sample, that is, the estimators related to $P_{n,\delta}$. From now on and for the sake of simplicity, we denote $\bx_i^*=ilr(\bx_i)$, $\bx_0^*=ilr(\bx_0)$ and $\bx^*=ilr(\bx)$. Then, $(\wb_{0,\delta}, \wbb_{1,\delta}^{*})$ satisfies
\begin{align}
 (\wb_{0,\delta}, \wbb_{1,\delta}^{*}) &=  \argmin_{(b_0, \bb_1^{*})}\left[ \frac{(1-\delta)}{n}\sum_{i=1}^n K_{\bH} \left(  \bx_i \ominus \bx\right)\, \rho_{c_1}\left\{\frac{y_i-b_0-\bb_1^{*\tras}  (\bx_i^*- \bx^*)}{\wsigma_\delta}\right\}\right.
 \nonumber\\
 &\left. +{\delta}\;K_{\bH} \left(  \bx_0 \ominus \bx\right)\, \rho_{c_1}\left\{\frac{y_0-b_0-\bb_1^{*\tras}  (\bx_0^*- \bx^*)}{\wsigma_\delta}\right\}\right]\,. 
 \label{eq:defwb}
\end{align}
Hence, differentiating  \eqref{eq:defwb}, we get that {$(\wb_{0,\delta}, \wbb_{1,\delta}^{*})$} satisfy
\begin{align}
\bcero &=\frac{(1-\delta)}{n}\sum_{i=1}^n K_{\bH} \left(  \bx_i \ominus \bx\right)\, \psi_{c_1}\left\{\frac{y_i-\wb_{0,\delta}-\wbb_{1,\delta}^{*\tras}  (\bx_i^*- \bx^*)}{\wsigma_\delta}\right\}  \left(\begin{array}{c}
		1\\
		\bx^*_i - \bx^*
	\end{array}\right) 
	\nonumber\\
	& + \delta K_{\bH} \left(  \bx_0 \ominus \bx\right)\, \psi_{c_1}\left\{\frac{y_0-\wb_{0,\delta}-\wbb_{1,\delta}^{*\tras}  (\bx_0^*- \bx^*)}{\wsigma_\delta}\right\} \left(\begin{array}{c}
		1\\
		\bx^*_0 - \bx^*
	\end{array}\right) \,.
	\label{eq:eqdifwb}
\end{align}
Differentiating \eqref{eq:eqdifwb} with respect to $\delta$, evaluating at $\delta=0$, recalling that $\werre_i=y_i-\wb_{0}-\wbb_{1}^{*\tras}  (\bx_i^*- \bx^*)$ and $\werre_0= y_0-\wb_{0 }-\wbb_{1 }^{*\tras}  (\bx_0^*- \bx^*)$ and using that  $(\wb_{0 }, \wbb_{1 }^{*})$  satisfies  \eqref{eq:estimadoreslineal}, we obtain
\begin{align*}
\bcero &= \,-\,  \frac{1}{n}\sum_{i=1}^n K_{\bH} \left(  \bx_i \ominus \bx\right)\, \psi_{c_1}\left(\frac{\werre_i}{\wsigma }\right) \left(\begin{array}{c}
		1\\
		\bx^*_i - \bx^*
	\end{array}\right) 
	  +  K_{\bH} \left(  \bx_0 \ominus \bx\right)\, \psi_{c_1}\left(\frac{\werre_0}{\wsigma }\right) \left(\begin{array}{c}
		1\\
		\bx^*_0 - \bx^*
	\end{array}\right) 
	\\
	& -  \frac{1}{n\;\wsigma} \sum_{i=1}^n K_{\bH} \left(  \bx_i \ominus \bx\right)\, \psi_{c_1}^{\prime}\left(\frac{\werre_i}{\wsigma}\right)  \left(\begin{array}{c}
		1\\
		\bx^*_i - \bx^*
	\end{array}\right)  \left[  \EIF(\wb_0; (y_0,\bx_0))+  \EIF(\wbb_1^{*}; (y_0,\bx_0))\trasp (\bx_i^*- \bx^*)\right]
	\\
	& - \EIF(\wsigma; (y_0,\bx_0)) \frac{1}{n\;\wsigma} \sum_{i=1}^n K_{\bH} \left(  \bx_i \ominus \bx\right)\, \psi_{c_1}^{\prime}\left(\frac{\werre_i}{\wsigma}\right) \frac{\werre_i }{\wsigma} \left(\begin{array}{c}
		1\\
		\bx^*_i - \bx^*
	\end{array}\right)\\	
&	= K_{\bH} \left(  \bx_0 \ominus \bx\right)\, \psi_{c_1}\left(\frac{\werre_0}{\wsigma }\right) \left(\begin{array}{c}
		1\\
		\bx^*_0 - \bx^*
	\end{array}\right)  - \EIF(\wsigma; (y_0,\bx_0)) \frac{1}{n\;\wsigma} \sum_{i=1}^n K_{\bH} \left(  \bx_i \ominus \bx\right)\, \psi_{c_1}^{\prime}\left(\frac{\werre_i}{\wsigma}\right) \frac{\werre_i }{\wsigma} \left(\begin{array}{c}
		1\\
		\bx^*_i - \bx^*
	\end{array}\right)
	\\
	& -  \frac{1}{n\;\wsigma} \sum_{i=1}^n K_{\bH} \left(  \bx_i \ominus \bx\right)\, \psi_{c_1}^{\prime}\left(\frac{\werre_i}{\wsigma}\right)  \left(\begin{array}{c}
		1\\
		\bx^*_i - \bx^*
	\end{array}\right) \left(\begin{array}{c}
		1\\
		\bx^*_i - \bx^*
	\end{array}\right)\trasp \left(\begin{array}{c}
		 \EIF(\wb_0; (y_0,\bx_0)) \\
		\EIF(\wbb_1^{*}; (y_0,\bx_0)) 
	\end{array}\right)   \,.
\end{align*}
Then using that $ \EIF(\wm; (y_0,\bx_0))= \EIF(\wb_0; (y_0,\bx_0))$,	\eqref{eq:IF-locallinear} follows easily.
\end{proof}

\begin{proof}[Proof of Proposition \ref{prop:IF-S-est}]
Let $\wtm_\delta(\cdot)$ stand for the initial estimator computed with the contaminated sample. Note that $\wtm_0=\wtm$. Then, we have that $\wsigma_\delta$ satisfies
\begin{equation*}
b= 	\frac{1-\delta}{n}  \sum_{i=1}^n   \rho_{c_0} \left(  \frac{ y_i-\wtm_\delta(\bx_i)}{\wsigma_\delta} \right)   +\delta  \rho_{c_0} \left(  \frac{ y_0-\wtm_\delta(\bx_0)}{\wsigma_\delta} \right) \,.
\end{equation*} 
Differentiating with respect to $\delta$ both sides of the previous  equation and evaluating at $\delta=0$, we get 
\begin{align*}
	0  =&  - \frac{1}{n}\sum_{i=1}^n  \rho_{c_0}\left(\frac{y_i-\wtm(\bx_i)}{\wsigma}\right) +  \rho_{c_0} \left(\frac{y_0-\wtm(\bx_0)}{\wsigma}\right) \\
	&\,-\,  \frac{1}{n} \sum_{i=1}^n   \psi_{c_0}\left(\frac{y_i-\wtm(\bx_i)}{\wsigma}\right)
	\left[\frac{ \EIF(\wtm(\bx_i),(y_0,\bx_0)) \wsigma + (y_i-\wtm(\bx_i)) \EIF(\wsigma,(y_0,\bx_0))}{\wsigma^2}   \right]   \,.
\end{align*}
Note that in this case we wrote $\EIF(\wtm(\bx_i),(y_0,\bx_0))$ since we are computing de derivative of $\wtm_\delta(\bx_i)$ with respect to $\delta$.

After some algebra and using the fact that
$$\frac{1}{n}\sum_{i=1}^n  \rho_{c_0}\left(\frac{y_i-\wtm(\bx_i)}{\wsigma}\right)=b\,,$$
 we easily obtain
$$\EIF(\wsigma,(y_0,\bx_0))= \wsigma\;\frac{\dst \rho_{c_0} \left(\frac{y_0-\wtm(\bx_0)}{\wsigma}\right) -b -
\frac{1}{n\, { \wsigma}} \sum_{i=1}^n   \psi_{c_0}\left(\frac{y_i-\wtm(\bx_i)}{\wsigma}\right)  \EIF(\wtm(\bx_i),(y_0,\bx_0))   }{\dst\frac{1}{n} \sum_{i=1}^n \chi_{c_0}\left(\frac{y_i-\wtm(\bx_i)}{\wsigma}\right)}\,,$$
concluding the proof.
\end{proof}


 \begin{proof}[Proof of Proposition \ref{prop:IFlocalmedian}]
		Using \eqref{eq:quantile}, we have that the $\alpha-$quantile of $\wtF_{\delta}(y|\bX=\bx)$, labelled $\wqu_{\delta}(\bx)$, satisfies
		$$
		\wG_{\delta}(\wqu_{\delta}(\bx),\bx)  =  \alpha\,\wefe_{\delta}(\bx)\,,
		$$
		where
		\begin{align*}
			\wG_{\delta}(y,\bx) &= \frac{(1-\delta)}{n} \sum_{i=1}^n K_{\bH} \left(  \bx_i \ominus \bx\right)  \itJ\left(\dst\frac{y-y_i}{g}\right) 
			+ \delta   K_{\bH} \left(  \bx_0 \ominus \bx\right) \itJ\left(\dst\frac{y-y_0}{g}\right) \\
			&= (1-\delta)  \wG(y,\bx) + \delta   K_{\bH} \left(  \bx_0 \ominus \bx\right) \itJ\left(\dst\frac{y-y_0}{g}\right)
			\\
			\wefe_{\delta}(\bx) & =  \frac{(1-\delta)}{n} \sum_{i=1}^n K_{\bH} \left(  \bx_i \ominus \bx\right)   + \delta   
			K_{\bH} \left(  \bx_0 \ominus \bx\right)   \\
			&= (1-\delta)  \wefe(\bx)  + \delta   K_{\bH} \left(  \bx_0 \ominus \bx\right) \,,
		\end{align*}  
		Hence, we have that
		\begin{align*}
			\alpha\,\Big\{(1-\delta)  \wefe(\bx)   & +  \delta   K_{\bH} \left(  \bx_0 \ominus \bx\right)\Big\}   = \frac{1}{n} \sum_{i=1}^n 
			K_{\bH} \left(  \bx_i \ominus \bx\right)  \itJ\left(\dst\frac{\wqu_{\delta}(\bx)-y_i}{g}\right) 
			\\
			&   + \delta  \left\{ K_{\bH} \left(  \bx_0 \ominus \bx\right) \itJ\left(\dst\frac{\wqu_{\delta}(\bx)-y_0}{g}\right)-\frac{1}{n} \sum_{i=1}^n K_{\bH} \left(  \bx_i \ominus \bx\right)  \itJ\left(\dst\frac{\wqu_{\delta}(\bx)-y_i}{g}\right) \right\} \,.
		\end{align*}
		Differentiating with respect  to $\delta$  and evaluating in $\delta=0$, yields
		\begin{align*}
			\alpha\,\left\{       K_{\bH} \left(  \bx_0 \ominus \bx\right)-   \wefe(\bx)\right\} & = \frac{1}{n} \sum_{i=1}^n 
			K_{\bH} \left(  \bx_i \ominus \bx\right)   J\left(\dst\frac{\wqu(\bx)-y_i}{g}\right) \frac{  \EIF(\wqu; (y_0,\bx_0))}{g}
			\\ 
			&   +    K_{\bH} \left(  \bx_0 \ominus \bx\right) \itJ\left(\dst\frac{\wqu(\bx)-y_0}{g}\right)-\frac{1}{n} \sum_{i=1}^n 
			K_{\bH} \left(  \bx_i \ominus \bx\right)  \itJ\left(\dst\frac{\wqu(\bx)-y_i}{g}\right)  \;.
		\end{align*}    
		Using that
		$$ \frac{1}{n} \sum_{i=1}^n K_{\bH} \left(  \bx_i \ominus \bx\right)  \itJ\left(\dst\frac{\wqu(\bx)-y_i}{g}\right) =\wG(\wqu(\bx),\bx)\;,$$
		and \eqref{eq:quantile}, we conclude that
		\begin{align*}
			\alpha\,\left\{       K_{\bH} \left(  \bx_0 \ominus \bx\right)-   \wefe(\bx)\right\} & = \frac{  \EIF(\wqu ; (y_0,\bx_0))}{g}\, \frac{1}{n} \sum_{i=1}^n K_{\bH} \left(  \bx_i \ominus \bx\right)   J\left(\dst\frac{\wqu(\bx)-y_i}{g}\right) 
			\\ 
			&   +     K_{\bH} \left(  \bx_0 \ominus \bx\right) \itJ\left(\dst\frac{\wqu(\bx)-y_0}{g}\right)-\alpha  \wefe(\bx)\;,
		\end{align*} 
		which  leads to
		$$       K_{\bH} \left(  \bx_0 \ominus \bx\right)\left\{ \alpha-\itJ\left(\dst\frac{\wqu(\bx)-y_0}{g}\right)\right\}=
		\EIF(\wqu ; (y_0,\bx_0)) \;\frac{1}{g\,n} \sum_{i=1}^n K_{\bH} \left(  \bx_i \ominus \bx\right)   J\left(\dst\frac{\wqu(\bx)-y_i}{g}\right)\,,$$
		concluding the proof.
	\end{proof}

%
%
%


\small
\bibliographystyle{apalike} 
\bibliography{Biblio_comp}

\end{document}